\documentclass[reqno,12pt]{amsart}

\usepackage[utf8]{inputenc}
\usepackage[T2A]{fontenc}
\usepackage[russian,english]{babel}
\usepackage{amsmath,amssymb}

\usepackage{xcolor}
\usepackage{mathrsfs}
\usepackage{amsaddr}
\usepackage[left=30mm,right=30mm,top=30mm,bottom=30mm]{geometry}
\usepackage{hyperref}
\usepackage{cite}
\usepackage{enumitem}

\newtheoremstyle{articleplain}{\medskipamount}{\medskipamount}{\itshape}{}%
{\bfseries}{.}{ }{\thmname{#1}\thmnumber{ #2}\thmnote{ {\normalfont #3}}}
\theoremstyle{articleplain}
\newtheorem{theorem}{Theorem}
\newtheorem{lemma}{Lemma}
\newtheorem{corollary}{Corollary}
\newtheoremstyle{articleupright}{\medskipamount}{\medskipamount}{\normalfont}{}%
{\bfseries}{.}{ }{}
\theoremstyle{articleupright}
\newtheorem{remark}{Remark}
\newtheorem{example}{Example}

\begin{document}
	
	\title[Eigenvalue Multiplicities for Boundary Value Problems]{Eigenvalue Multiplicities for Boundary Value Problems for Symmetric Differential Systems with Nevanlinna-Type Dependence on the Spectral Parameter}

	\author[Volodymyr Khrabustovskyi]{Volodymyr Khrabustovskyi}
	
	\date{}
	
	\address{Ukrainian State University of Railway Transport,   Kharkiv, Ukraine}
	\email{v$\_$khrabustovskyi@ukr.net}
	

	
	\begin{abstract}
		M.G. Krein's theorem on the equality of the geometric and
		algebraic multiplicities of eigenvalues 
		of self-adjoint  boundary value problems for a cannonical system		
		is generalized to   boundary value problems
		for a symmetric differential system in which the spectral
		parameter $\lambda$ enters in a Nevanlinna manner and in which the boundary conditions
		depend on $\lambda$. In the two-dimensional case, a complete analysis
		of eigenvalue multiplicities is carried out. In the case of a linear
		occurrence of $\lambda$ in the system, a description of maximal dissipative extensions
		of the corresponding minimal relation is given.
	\end{abstract}

	\maketitle

	\thispagestyle{empty}
	
	\section{Introduction}
	\label{section1}
	
	In a finite-dimensional Hilbert space $\mathfrak H$, we consider
	the system of differential equations
	\begin{gather}
		l[x]\equiv
		\frac{i}{2}\left((Q(t)x(t))'+Q(t)x'(t)\right)
		=H_\lambda(t)x(t),\qquad a\leq t\leq b,
		\label{1}
	\end{gather}
	where the $m\times m$ matrix coefficients
	$Q(t)=Q^*(t)\in AC_{\mathrm{loc}}$,
	$H_\lambda(t)=H_{\bar \lambda}^*(t)$ depend on $\lambda$ in a Nevanlinna manner
	(a more detailed description of the properties of $H_\lambda(t)$ is given in {\color{black}Section~\ref{section3}});
	$\det Q(t)\neq 0$.
	
	A two-dimensional system of the form {\color{black}\eqref{1}}, containing the spectral parameter
	$\lambda$ fractionally linearly, was considered by H. Weyl {\color{black}\cite{21}} in connection
	with the Nevanlinna--Pick problem.
	
	Also, as is known (see {\color{black}\cite{11}}, {\color{black}\cite{12}} and the references therein), a system of the form {\color{black}\eqref{1}} can be obtained from the system
	$m[y]=\lambda n[y]$, generated by a pair of symmetric
	differential expressions $m[y]$ and $n[y]$ of orders $r$ and $s$,
	respectively, where $r+ s>0$, $s$ is even
	(for $s=0$, see {\color{black}\cite{13}} for the reduction to system {\color{black}\eqref{1}}).
	Symmetric systems of higher-order differential equations containing $\lambda$
	nonlinearly can also be reduced to system {\color{black}\eqref{1}} (see {\color{black}\cite{12}}). Some
	difference systems can likewise be reduced to system {\color{black}\eqref{1}} {\color{black}\cite{1}}.
	
	Therefore, the results of the paper are almost automatically transferred
	(in the corresponding form) to the above-mentioned systems.
	
	We also mention paper {\color{black}\cite{16}}, in which, for system {\color{black}\eqref{1}}
	(with $Q(t)=J=J^{-1}$), invariance of the ranks of the limiting
	Weyl matrix disks was proved, as well as paper {\color{black}\cite{17}}
	(where $Q(t)=J=J^{-1}$) and papers {\color{black}\cite{10}}, {\color{black}\cite{12}}, in which
	resolvents of boundary value problems associated with system {\color{black}\eqref{1}} were studied.
	
	{\color{black}Section~\ref{section2}} presents the results of {\color{black}\cite[Part II]{10}} in the finite-dimensional case, reformulated in a form suitable for their application in {\color{black}Sections~\ref{section3} and~\ref{section4}}, which contain the main results of the paper.
	
	Also, in {\color{black}Section~\ref{section2}} for the case when system {\color{black}\eqref{1}} contains the spectral
	parameter linearly, i.e. has the form
	\begin{gather}
		l[x]=H(t)x
		+\lambda W(t)x,
		\label{2}
	\end{gather}
	where 
	$H(t)=H^*(t)$,
	$0\le W(t)\in M_m(\mathbb C)$,
	$H(t),W(t)\in L^1_{\rm loc}$,
	a description is given of maximal dissipative extensions
	of the corresponding minimal relation in $L_W^2(a,b)$.
	
	We note that, using {\color{black}\cite[Part~II]{10}} and {\color{black}\cite{12}}, this description can be readily extended to the infinite-dimensional case.
	
	Our description is based not on the Hermitian or maximal dissipative relations in $\mathfrak H$
	often used (see, for example, {\color{black}\renewcommand{\citepunct}{,}\cite{8,19}}) in the extension theory of differential
	operators, but on the description {\color{black}\cite[Part II]{10}} of maximal semidefinite subspaces in spaces with an indefinite
	metric generated by the matrix
	$\mathcal Q=\operatorname{diag}(-Q(a),Q(b))$.
	
	We note that in {\color{black}\cite{18}}, where a description of regular self-adjoint
	boundary value problems  for operator differential equations
	of arbitrary order  is given, it is pointed out that
	some considerations in that article could be carried out in the language of
	the theory of spaces with an indefinite metric.
	The connection between maximal dissipative (accumulative) relations and maximal
	semidefinite subspaces in a space with metric
	generated by the operator
	$$
	\begin{pmatrix}
		0 & -iI\\
		iI & 0
	\end{pmatrix},
	$$
	was demonstrated in the article {\color{black}\cite{7}}, which contains a description of regular dissipative (accumulative) boundary value problems for
	the operator equation $m[y]=\lambda y$ of even order.
	
	In our view, our approach is more natural and convenient
	(especially for systems corresponding to higher-order equations), since,
	in particular, it does not require as in {\color{black}\renewcommand{\citepunct}{,}\cite{2,7,18}} special combinations and transformations
	of boundary values to form in $\mathfrak H$ 
	Hermitian or maximal  dissipative relation.

	In {\color{black}Section~\ref{section3}}, generalizations of M.G. Krein's theorem {\color{black}\renewcommand{\citepunct}{,}\cite{6,14}}
	on the equality of the geometric and algebraic multiplicities of eigenvalues
	of  self-adjoint boundary value problems for  canonical systems
	of differential equations are obtained.
	
	First, this theorem is generalized to   boundary value problems for system {\color{black}\eqref{1}}
	with self-adjoint boundary conditions, and then to boundary value problems
	for this system with certain types of boundary conditions depending
	on $\lambda$.
	
	In {\color{black}Section~\ref{section4}}, in the two-dimensional case, a complete investigation
	of the multiplicities of eigenvalues of  boundary value problems for system {\color{black}\eqref{1}}
	with boundary conditions depending on $\lambda$ is carried out. This result
	is refined for a real system {\color{black}\eqref{1}} with coupled self-adjoint
	boundary conditions. In the case of system {\color{black}\eqref{1}} to which
	the Sturm--Liouville equation is reduced, our results imply the main
	result of {\color{black}\cite{4}} on the multiplicity of eigenvalues of  regular
	Sturm--Liouville boundary value problems, which was obtained in {\color{black}\cite{4}} by methods
	completely different from those used in the present paper.
	
	We note that many aspects of the problems studied in this paper are discussed in the monographs {\color{black}
		\cite{1,2,3,4a,6,8,19,19a,22,23}}.

	\section{Maximal $\mathcal Q$-semidefinite matrix pairs and maximal dissipative extensions}
	\label{section2}
	
	In this section, system {\color{black}\eqref{2}} is considered, to which, as is known
	$\text{{\color{black}\renewcommand{\citepunct}{,}\cite{2,9,15}}}$, there may correspond not an operator in $L_W^2(a,b)$, but a relation.
	
	Denote by $\mathcal L'_0$ the minimal nonclosed symmetric
	relation in $L_W^2(a,b)$:
	
	\begin{gather}
		\mathcal L'_0=
		\left\{
		\{\widetilde{x}(t),\widetilde{f}(t)\}\ \middle|\
		\widetilde{x}(t)\overset{L_W^2(a,b)}{=}x(t)\in AC_{\mathrm{comp}}(a,b),
		\right.
		\notag\\
		\left.
		\widetilde{f}(t)\overset{L_W^2(a,b)}{=}f(t),\quad
		f(t)\in\mathfrak{H}\ \forall t,\quad
		l[x]-H(t)x=W(t)f
		\right\}.
		\notag
	\end{gather}
	
	Denote $\mathcal L_0=\overline{\mathcal L'_0}$.\footnote{
		It may happen that $\mathcal D(\mathcal L_0)=\{0\}$.
		Conditions under which $\mathcal D(\mathcal L_0)=\{0\}$ or
		$\mathcal D(\mathcal L_0)\ne\{0\}$ are given in {\color{black}\cite{9}}.
	}
	
	It was shown in {\color{black}\cite{15}} (see also {\color{black}\cite{2}}) that
	\begin{multline}
		\mathcal L_0^*=
		\left\{
		\{\widetilde{x}(t),\widetilde{f}(t)\}\ \middle|\
		\widetilde{x}(t)\overset{L_W^2(a,b)}{=}x(t)\in AC_{\mathrm{loc}},
		\right.
		\\
		\left.
		\widetilde{f}(t)\overset{L_W^2(a,b)}{=}f(t),\quad
		f(t)\in\mathfrak{H}\ \forall t,\quad
		l[x]-H(t)x=W(t)f
		\right\}.
		\label{2a}
	\end{multline}
	
	In what follows, we assume that $\mathcal L_0^*$ consists of pairs
	$\{x(t),f(t)\}$ from {\color{black}\eqref{2a}}.
	
	Further in the paper it is assumed that
	\begin{gather}
		\exists\,\lambda_0\in\mathbb C:\qquad
		\int_a^b X_{\lambda_0}^*(t)W(t)X_{\lambda_0}(t)\,dt>0,
		\label{3}
	\end{gather}
	where $X_\lambda(t)$ is such a matrix solution of equation {\color{black}\eqref{2}} that
	$X_\lambda(a)=I_m$, and $I_m$ is the identity $m\times m$ matrix.
	
	As shown in {\color{black}\cite{13}}, fulfillment of condition {\color{black}\eqref{3}} implies its fulfillment
	with $\lambda_0$ replaced by $\forall\lambda\in\mathbb C$.
	It also follows from {\color{black}\eqref{3}} that
	\begin{gather}
		\mathcal L_0=
		\left\{
		\{x(t),f(t)\}\ \middle|\
		x(t)\in AC_{\mathrm{loc}},\quad x(a)=x(b)=0,
		\right.
		\notag\\
		\left.
		f(t)\in L_W^2(a,b),\quad
		f(t)\in\mathfrak{H}\ \forall t,\quad
		l[x]-H(t)x=W(t)f
		\right\}.
		\notag
	\end{gather}
	
	To describe maximal dissipative extensions of the relation
	$\mathcal L_0$, we shall need the following notions and {\color{black}Lemma \ref{lemma1}}.
	
	Let $\Gamma_a,\Gamma_b$ denote matrices such that
	\begin{gather}
		\Gamma_a^*Q(a)\Gamma_a
		=
		\Gamma_b^*Q(b)\Gamma_b
		=
		J=J^*=J^{-1}.
		\label{4}
	\end{gather}
	Represent the matrix $J$ in the form
	\begin{gather}
		J=P_+-P_-,
		\notag
	\end{gather}
	where $P_\pm$ are a pair of mutually complementary orthogonal projections.
	
	Let $A$ and $B$ be $m\times m$ matrices. We say that the matrix
	pair $(A,B)$ is \emph{nondegenerate} if
	\begin{gather}
		A^*A+B^*B>0.
		\label{5}
	\end{gather}
	Denote
	\begin{gather}
		\mathcal Q=\operatorname{diag}(-Q(a),Q(b)),
		\notag
		\\
		\mathcal Q[A,B]
		=
		(A^*,B^*)\mathcal Q
		\begin{pmatrix}
			A\\
			B
		\end{pmatrix}.
		\notag
	\end{gather}
	
	We say that the matrix pair $(A,B)$ is
	\emph{$\mathcal Q$-nonnegative}, or \emph{$\mathcal Q$-nonpositive},
	or \emph{$\mathcal Q$-neutral}, if respectively
	\begin{gather}
		\mathcal Q[A,B]\geq 0,\qquad
		\mathcal Q[A,B]\leq 0,\qquad
		\mathcal Q[A,B]=0.
		\notag
	\end{gather}
	We say that two matrix pairs $(A,B)$ and $(A_1,B_1)$ are
	\emph{$\mathcal Q$-orthogonal} if
	\begin{gather}
		(A_1^*,B_1^*)\mathcal Q
		\begin{pmatrix}
			A\\
			B
		\end{pmatrix}
		=0.
		\notag
	\end{gather}
	
	We formulate, in the form of a lemma convenient for further use,
	some results from {\color{black}\cite{10}} (where $\dim\mathfrak{H}=\infty$)
	for the finite-dimensional case.
	
	\begin{lemma}\label{lemma1}\leavevmode 
		\begin{enumerate}[label={$\arabic*^\circ$},leftmargin=*]
			\item Let the nondegenerate matrix pair $(A,B)$ be
			either $\mathcal Q$-nonnegative, or $\mathcal Q$-nonpositive,
			or $\mathcal Q$-neutral. Then the subspace
			\begin{gather}
				L=\{Ah\oplus Bh\mid h\in\mathfrak{H}\}\subseteq\mathfrak{H}^2
				\label{6}
			\end{gather}
			is maximal $\mathcal Q$-nonnegative,
			or $\mathcal Q$-nonpositive, or $\mathcal Q$-neutral,
			respectively.
			
			Conversely, let the subspace $L\subseteq\mathfrak{H}^2$ be
			maximal $\mathcal Q$-nonnegative,
			or $\mathcal Q$-nonpositive, or $\mathcal Q$-neutral.
			Then there exists a nondegenerate, respectively,
			$\mathcal Q$-nonnegative, or $\mathcal Q$-nonpositive,
			or $\mathcal Q$-neutral matrix pair $(A,B)$ such that
			the subspace $L$ can be written with its help in the form {\color{black}\eqref{6}}.
			
			\item Let the nondegenerate matrix pair $(A,B)$ be
			$\mathcal Q$-nonnegative
			($\mathcal Q$-nonpositive). Denote
			
			\begin{gather}
				S=P_+\Gamma_b^{-1}B+P_-\Gamma_a^{-1}A,
				\qquad
				S_1=P_+\Gamma_a^{-1}A-P_-\Gamma_b^{-1}B.
				\notag
			\end{gather}
			
			Then $\det S\ne0$ ($\det S_1\ne0$), and the pair $(A,B)$
			is parameterized as follows:
			
			\begin{gather}
				A=\Gamma_a(P_-+P_+K_+)S
				\qquad
				\left(
				A=\Gamma_a(P_++P_-K_-)S_1
				\right),
				\label{7}
				\\
				B=\Gamma_b(P_+-P_-K_+)S
				\qquad
				\left(
				B=\Gamma_b(P_+K_--P_-)S_1
				\right),
				\label{8}
			\end{gather}
			where the matrix
			\begin{gather}
				K_+=S_1S^{-1}
				\qquad
				\left(
				K_-=SS_1^{-1}
				\right)
				\notag
			\end{gather}
			is a contraction.
			
			If the nondegenerate matrix pair $(A,B)$ is
			$\mathcal Q$-neutral (and hence nondegenerate
			$\mathcal Q$-nonnegative and $\mathcal Q$-nonpositive
			simultaneously), then in representations {\color{black}\eqref{7}}, {\color{black}\eqref{8}} the matrices $K_\pm$
			are unitary.
			
			Conversely, let $K_+$ ($K_-$) be an arbitrary contractive
			$m\times m$ matrix, and $S$ ($S_1$) an arbitrary
			nondegenerate $m\times m$ matrix. Using these matrices, define
			the matrices $A$ and $B$ by formulas {\color{black}\eqref{7}} ({\color{black}\eqref{8}}).
			Then the matrix pair $(A,B)$ will be nondegenerate
			$\mathcal Q$-nonnegative
			($\mathcal Q$-nonpositive).
			
			The correspondence between matrix pairs $(A,B)$ and contractions
			$K_+$ ($K_-$) in parametrization {\color{black}\eqref{7}} ({\color{black}\eqref{8}}) is one-to-one.
			
			Nondegenerate $\mathcal Q$-nonnegative and
			$\mathcal Q$-nonpositive matrix pairs are
			$\mathcal Q$-orthogonal if and only if  their corresponding contractive matrices
			$K_+$ and $K_-$ are related by
			\begin{gather}
				K_-=K_+^*.
				\notag
			\end{gather}
		\end{enumerate}
	\end{lemma}
	
	Taking into account the relation between semidefinite
	pairs and subspaces formulated in {\color{black}Lemma \ref{lemma1}}, we conclude from the theory of spaces with
	an indefinite metric (see, for example, {\color{black}\cite{1a}}) that a pair
	$\mathcal Q$-orthogonal to a nondegenerate
	$\mathcal Q$-nonnegative ($\mathcal Q$-neutral) pair
	is $\mathcal Q$-nonpositive
	($\mathcal Q$-neutral).
	
	\begin{theorem}\label{theorem1} 
		Let the relation $\mathcal L$ be a maximal dissipative
		(self-adjoint) extension of the relation $\mathcal L_0$.
		Then there exists a nondegenerate $\mathcal Q$-nonnegative
		($\mathcal Q$-neutral) matrix pair $(A,B)$ such that
		$\forall x(t)\in\mathcal D(\mathcal L)$ satisfies the boundary
		condition in the form
		\begin{gather}
			\exists\,h=h(x)\in\mathfrak{H}:\qquad
			x(a)=Ah,\qquad x(b)=Bh,
			\label{9}
		\end{gather}
		and the boundary condition in the form of the linear equation
		\begin{gather}
			B_1^*Q(b)x(b)-A_1^*Q(a)x(a)=0,
			\label{10}
		\end{gather}
		where $(A_1,B_1)$ is an arbitrary nondegenerate matrix pair
		$Q$-orthogonal to the matrix pair $(A,B)$ from boundary condition {\color{black}\eqref{9}}.
		
		Conversely, let $(A,B)$ be an arbitrary nondegenerate
		$\mathcal Q$-nonnegative ($\mathcal Q$-neutral)
		matrix pair and let $(A_1,B_1)$ be an arbitrary
		nondegenerate matrix pair $Q$-orthogonal to the matrix
		pair $(A,B)$. Then boundary condition {\color{black}\eqref{9}} or boundary condition {\color{black}\eqref{10}} generates
		a maximal dissipative (self-adjoint) extension
		of the relation $\mathcal L_0$.
		
		The correspondence between maximal dissipative
		(self-adjoint) extensions of the relation $\mathcal L_0$ and
		contractive (unitary) matrices $K_+$ in the parametrization {\color{black}\eqref{7}}, {\color{black}\eqref{8}}
		of the corresponding nondegenerate $\mathcal Q$-nonnegative
		($\mathcal Q$-neutral) matrix pairs is one-to-one\footnote{The description of maximal accumulative extensions of relation $\mathcal L_0$ can be obtain analogously with the help of nondegenerate $\mathcal Q$-nonpositive matrix pairs.}.
	\end{theorem}
	
	\begin{proof}
		Let the relation
		\begin{gather}
			\mathcal L=\{\{x(t),f(t)\}\}\subset\mathcal L_0^*
			\notag
		\end{gather}
		be a dissipative (symmetric) extension of the relation
		$\mathcal L_0$. This means (see, e.g., {\color{black}\cite{2}}) that
		\begin{gather}
			\operatorname{Im}(f(t),x(t))_{L_W^2(a,b)}
			\geq 0
			\qquad (=0).
			\label{11}
		\end{gather}
		But
		\begin{gather}
			2\operatorname{Im}(f(t),x(t))_{L_W^2(a,b)}
			=
			(x^*(a),x^*(b))
			\mathcal Q
			\begin{pmatrix}
				x(a)\\
				x(b)
			\end{pmatrix}.
			\label{12}
		\end{gather}
		
		We shall need the following lemma.
		\begin{lemma}\label{lemma2}
			$\forall\, h_1\oplus h_2\in\mathfrak{H}^2$ there exists
			$x(t)\in\mathcal D(\mathcal L_0^*)$ such that
			$x(a)=h_1$, $x(b)=h_2$.
		\end{lemma}
		
		\begin{proof}
			By virtue of the well-known identity
			\begin{gather}
				X_{\bar\lambda}^*(t)Q(t)X_\lambda(t)=Q(a)
				\label{13}
			\end{gather}
			the vector function
			\begin{gather}
				x(t)=X_0(t)h_1+
				X_0(t)Q^{-1}(a)
				\int_a^t X_0^*(\tau)W(\tau)f(\tau)\,d\tau
				\label{14}
			\end{gather}
			is a solution of the equation $l[x]-H(t)x=W(t)f(t)$ such that
			$x(a)=h_1$ for every $f(t)\in L_W^2(a,b)$.
			
			Let
			\begin{gather}
				f(t)=X_0(t)\Delta^{-1}Q(a)
				\left(X_0^{-1}(b)h_2-h_1\right),
				\label{15}
			\end{gather}
			where
			\begin{gather}
				\label{15a}
				\Delta=\int_a^b X_0^*(t)W(t)X_0(t)\,dt>0
			\end{gather}
			by virtue of {\color{black}\eqref{3}}. Then the vector function $x(t)$ defined
			by formulas {\color{black}\eqref{14}}, {\color{black}\eqref{15}} also satisfies the condition
			$x(b)=h_2$, and therefore is the required one. {\color{black}Lemma \ref{lemma2}} is proved.
		\end{proof}
		
		Let us return to the proof of {\color{black}Theorem \ref{theorem1}}.
		
		Let the relation
		$\mathcal L $ be a maximal
		dissipative (self-adjoint) extension of the relation
		$\mathcal L_0$. It follows from {\color{black}\eqref{11}}, {\color{black}\eqref{12}}, {\color{black}\eqref{15a}} and {\color{black}Lemma \ref{lemma2}} that 
		$L=\{x(a)\oplus x(b)|\, x(t)\in D(\mathcal L)\}$
		is a maximal
		$\mathcal Q$-nonnegative
		($\mathcal Q$-neutral) subspace, and conversely,
		for every maximal $\mathcal Q$-nonnegative
		($\mathcal Q$-neutral) subspace $L$ there exists
		a maximal dissipative (self-adjoint) extension
		$\mathcal L $ of the relation $\mathcal L_0$
		such that 
		$\forall x(t)\in D(\mathcal L)$:
		$x(a)\oplus x(b)\in L$.
		
		The correspondence between maximal dissipative
		(self-adjoint) extensions and maximal
		$\mathcal Q$-nonnegative
		($\mathcal Q$-neutral) subspaces is
		one-to-one.
		
		Boundary conditions {\color{black}\eqref{9}} and {\color{black}\eqref{10}} are equivalent, since condition {\color{black}\eqref{10}}
		means that the vector $x(a)\oplus x(b)$ is $\mathcal Q$-orthogonal to the
		subspace
		$
		\{A_1h\oplus B_1h \mid h\in\mathfrak H\},
		$
		and hence $x(a)\oplus x(b)\in L$  {\color{black}\eqref{6}}.
		
		The assertions of the theorem now follow from {\color{black}Lemma \ref{lemma1}}.
		{\color{black}Theorem \ref{theorem1}} is proved.
	\end{proof}
	
	In numerous works (see, for example, 
	{\color{black}\cite{2a,7,8,18,19}}
	boundary conditions are given by means of relations.
	The following connection between nondegenerate
	$\mathcal Q$-nonnegative matrix pairs and maximal
	dissipative relations follows from {\color{black}Lemma \ref{lemma1}}.
	
	\begin{lemma}\label{lemma3} 
		Let $(A,B)$ be a nondegenerate
		$\mathcal Q$-nonnegative
		($\mathcal Q$-neutral) matrix pair,
		\begin{gather}
			L=\{Ah\oplus Bh\mid h\in\mathfrak{H}\}.
			\label{16}
		\end{gather}
		Then the subspace
		\begin{gather}
			M=
			\begin{pmatrix}
				-iI_m & iI_m\\
				I_m  & I_m
			\end{pmatrix}
			\begin{pmatrix}
				P_- & P_+\\
				P_+ & -P_-
			\end{pmatrix}
			\begin{pmatrix}
				\Gamma_a^{-1} & 0\\
				0 & \Gamma_b^{-1}
			\end{pmatrix}
			L
			\label{17}
		\end{gather}
		is a maximal dissipative
		(self-adjoint) relation in $\mathfrak{H}$.
		
		Conversely, for every maximal dissipative
		(self-adjoint) relation $M$ in $\mathfrak{H}$
		there exists a nondegenerate $\mathcal Q$-nonnegative
		($\mathcal Q$-neutral) matrix pair $(A,B)$ such
		that {\color{black}\eqref{16}}, {\color{black}\eqref{17}} hold.
		
		The correspondence between the contractions $K_+$ in the parametrization
		{\color{black}\eqref{7}}, {\color{black}\eqref{8}} of matrix pairs and the relations is one-to-one.
	\end{lemma}
	
	It follows from {\color{black}\eqref{7}}, {\color{black}\eqref{8}}, {\color{black}\eqref{16}}, {\color{black}\eqref{17}} that if $M$ {\color{black}\eqref{17}} is represented 
	in the form 
	$M=\{x,x'\}$, then
	\begin{gather*}
		x=i(K_+-I_m)Sh,\quad
		x'=(K_++I_m)Sh,\quad h\in\mathfrak H, 
	\end{gather*}
	whence the well-known (see {\color{black}\cite{7,18}}) equation
	\begin{gather*}
		(K_+-I_m)x'+i(K_++I_m)x=0,
	\end{gather*}
	defining the relation $M$ follows.
	
	A different approach to the parametrization of dissipative relations
	was developed in {\color{black}\cite{2}}.
	
	We shall call a $\mathcal Q$-nonnegative
	($\mathcal Q$-neutral) matrix pair $(A,B)$
	\textit{separated} if
	\begin{gather}
		A^*Q(a)A\leq 0\;(=0),\qquad
		B^*Q(b)B\geq 0\;(=0).
		\label{18}
	\end{gather}
	
	A separated $\mathcal Q$-nonpositive pair
	is defined analogously.
	
	We formulate, in the form of a lemma convenient for further
	use, some results from {\color{black}\cite{10}}
	(where $\dim\mathfrak{H}=\infty$) for the finite-dimensional case.
	
	\begin{lemma}\label{lemma4}
		Let
		$\mathfrak{H}=\mathfrak{H}_1\oplus\mathfrak{H}_2$,
		$\dim\mathfrak{H}_1=p$, $\dim\mathfrak{H}_2=q$ and let
		\begin{gather}
			J=
			\begin{pmatrix}
				I_p & 0\\
				0 & -I_q
			\end{pmatrix},
			\qquad
			P_+=
			\begin{pmatrix}
				I_p & 0\\
				0 & 0
			\end{pmatrix},
			\qquad
			P_-=
			\begin{pmatrix}
				0 & 0\\
				0 & I_q
			\end{pmatrix}.
			\label{19}
		\end{gather}
		
		Then a nondegenerate $\mathcal Q$-nonnegative
		($\mathcal Q$-neutral) matrix pair $(A,B)$
		is separated if and only if the contractive
		(unitary) matrix $K_+$ in representation {\color{black}\eqref{7}}, {\color{black}\eqref{8}}
		of this pair has the form
		\begin{gather}
			K_+=
			\begin{pmatrix}
				0 & K_{12}\\
				K_{21} & 0
			\end{pmatrix},
			\label{20}
		\end{gather}
		where the blocks $K_{12}$ and $K_{21}$ have sizes
		$p\times q$ and $q\times p$, respectively, and consequently
		
		\begin{gather}
			A=\Gamma_a
			\begin{pmatrix}
				0 & K_{12}\\
				0 & I_q
			\end{pmatrix}S,
			\qquad
			B=\Gamma_b
			\begin{pmatrix}
				I_p & 0\\
				-K_{21} & 0
			\end{pmatrix}S.
			\label{21}
		\end{gather}
		($S$ is defined in {\color{black}Lemma~\ref{lemma1}}).
		
	\end{lemma}
	
	The following corollary follows from {\color{black}Lemmas \ref{lemma1},\ref{lemma4}} and from the fact that 
	$K_-=K^*_+$ in {\color{black}\eqref{7}}, {\color{black}\eqref{8}}, when the corresponding matrix pairs 
	are $\mathcal Q$-orthogonal.
	
	\begin{corollary}\label{corollary1}\leavevmode 
		\begin{enumerate}[label={$\arabic*^\circ$},leftmargin=*]
			\item Let a nondegenerate
			$\mathcal Q$-nonnegative
			($\mathcal Q$-neutral) matrix pair $(A,B)$
			be separated. Then a nondegenerate
			$\mathcal Q$-orthogonal matrix pair\,\footnote{Which is $\mathcal Q$ nonpositive ($\mathcal Q$-neutral).} $(A_1,B_1)$
			is also separated and 
			$A_1^* Q(a)A=0$, $B_1^* Q(b)B=0$.
			
			\item Nondegenerate $\mathcal Q$-neutral
			separated pairs exist if and only if
			$p=q$.
		\end{enumerate}
	\end{corollary}
	
	We shall call a boundary condition in form {\color{black}\eqref{9}} in {\color{black}Theorem \ref{theorem1}}
	\textit{separated} if the matrix pair $(A,B)$
	is separated.
	
	We shall call a boundary condition in form {\color{black}\eqref{10}} in {\color{black}Theorem \ref{theorem1}}
	\textit{separated} if it has the form
	\begin{gather*}
		A_1^*Q(a)x(a)=0,\qquad
		B_1^*Q(a)x(b)=0.
	\end{gather*}
	
	It follows from {\color{black}Lemmas \ref{lemma1},\ref{lemma4}}  that in {\color{black}Theorem \ref{theorem1}} separation
	of the boundary condition in form {\color{black}\eqref{9}} is equivalent to separation
	of the boundary condition in form {\color{black}\eqref{10}}.
	
	We shall call a boundary condition in the form {\color{black}\eqref{9}}
	in {\color{black}Theorem~\ref{theorem1}} \emph{coupled} if $\mathrm{det}A\not=0$ or
	$\mathrm{det}B\not=0$. In this case boundary condition {\color{black}\eqref{9}}
	is, obviously, equivalent to a boundary condition of the form 
	\begin{gather}
		\label{21+}
		x(b)=C x(a)\text{ or }
		x(a)=C x(b),
	\end{gather} 
	where $C=BA^{-1}$ or $C=AB^{-1}$,
	and the matrix pair $(I_m,C)$ or 
	the matrix pair $(C,I_m)$ is $\mathcal Q$-nonnegative ($\mathcal Q$-neutral), respectively
	\footnote{In boundary conditions {\color{black}\eqref{9}}, {\color{black}\eqref{10}} one has: 
		$\det A\not=0\ \Leftrightarrow\det A_1\not=0,\, \det B\not=0\ \Leftrightarrow\ \det B_1\not=0 $. This follows, for example, from
		{\color{black}Lemma \ref{lemma1}} and from $\mathcal Q$-orthogonality of the matrix pairs 
		$(I_m,C)$, $(Q^{-1}(a)C^*,Q^{-1}(b))$ and $(C,I_m)$,
		$(Q^{-1}(a),Q^{-1}(b)C^*) $ with arbitrary $m\times m$ matrix $C$.}.
	
	Let $C$ be an arbitrary $m\times m$ matrix 
	such that matrix pair $(I_m,C)$ or $(C,I_m)$ is $\mathcal Q$-nonnegative
	($\mathcal Q$-neutral).
	The boundary condition of the first or of the second form {\color{black}\eqref{21+}} we also call
	\emph{coupled}.
	
	\begin{example}\label{example1} \textbf{A class  of mixed separated-coupled  boundary conditions
			for a canonical system.}
		
		Let
		$\mathfrak{H}=\mathfrak{H}_1\oplus\mathfrak{H}_2\oplus\mathfrak{H}_3$,
		where
		$\dim\mathfrak{H}_1=\dim\mathfrak{H}_3=k$,
		$\dim\mathfrak{H}_2=l$, and let in the expression $l[x]$
		the coefficient $Q(t)$ be equal to
		
		\begin{gather}
			Q(t)=
			\begin{pmatrix}
				0 & 0 & iI_k\\
				0 & I_l & 0\\
				-iI_k & 0 & 0
			\end{pmatrix}.
			\label{22}
		\end{gather}
		
		Let in {\color{black}\eqref{7}}, {\color{black}\eqref{8}} the contractive matrix $K_+$ be equal to
		
		\begin{gather}
			K_+=
			\begin{pmatrix}
				0 & 0 & K_{13}\\
				0 & K_{22} & 0\\
				K_{31} & 0 & 0
			\end{pmatrix},
			\label{23}
		\end{gather}
		where the blocks $K_{13}$, $K_{31}$ have sizes $k\times k$,
		and the block $K_{22}$ has size $l\times l$.
		
		Then, by virtue of {\color{black}\eqref{7}}, {\color{black}\eqref{8}}, in boundary condition {\color{black}\eqref{10}}
		\begin{gather}
			A_1^*Q(a)=S_1^*
			\begin{pmatrix}
				-i\dfrac{I_k+K_{13}}{\sqrt{2}} & 0 &
				\dfrac{I_k-K_{13}}{\sqrt{2}}\\
				0 & I_l & 0\\
				0 & 0 & 0
			\end{pmatrix},
			\label{24}
			\\
			B_1^*Q(b)=S_1^*
			\begin{pmatrix}
				0 & 0 & 0\\
				0 & K_{22} & 0\\
				i\dfrac{I_k-K_{31}}{\sqrt{2}} & 0 &
				\dfrac{I_k+K_{31}}{\sqrt{2}}
			\end{pmatrix}.
			\label{25}
		\end{gather}
		
		Since $\mathrm{det} S_1\not=0$ and the vector function $x(t)$ in boundary condition {\color{black}\eqref{10}}
		is equal to
		$x(t)=x_1(t)\oplus x_2(t)\oplus x_3(t)$, where
		$x_j(t)\in\mathfrak{H}_j$, $j=1,2,3$, boundary condition
		{\color{black}\eqref{10}} can be written in the following form
		\begin{gather}
			(K_{13}-I_k)x_3(a)
			+i(K_{13}+I_k)x_1(a)=0,
			\label{26}\\
			x_2(a)=K_{22}x_2(b),
			\label{27}\\
			(K_{31}+I_k)x_3(b)
			-i(K_{31}-I_k)x_1(b)=0.
			\label{28}
		\end{gather}
		
		If the matrix $K_{13}$ ($K_{31}$) is unitary, and hence
		\begin{gather*}
			K_{13}=-e^{2i\alpha}
			\qquad
			\left(K_{31}=e^{2i\beta}\right),
		\end{gather*}
		where $\alpha=\alpha^*$ ($\beta=\beta^*$), then boundary
		condition {\color{black}\eqref{26}} (boundary
		condition {\color{black}\eqref{28}}) can be written in the following form
		\begin{gather}
			-\cos\alpha\,x_3(a)+\sin\alpha\,x_1(a)=0
			\qquad
			\left(
			\cos\beta\,x_3(b)+\sin\beta\,x_1(b)=0
			\right).
			\label{29}
		\end{gather}
		
		For $l=0$, condition {\color{black}\eqref{27}} disappears and boundary condition {\color{black}\eqref{10}},
		{\color{black}\eqref{22}}--{\color{black}\eqref{25}} is separated and can be written in the form {\color{black}\eqref{26}}, {\color{black}\eqref{28}}.
		If $k=0$, then boundary condition {\color{black}\eqref{10}}, {\color{black}\eqref{22}}-{\color{black}\eqref{25}} is coupled. 
		
		Conditions {\color{black}\eqref{29}} imply the description obtained in {\color{black}\cite{18}}
		of separated self-adjoint boundary conditions for
		symmetric differential expressions of even order.
	\end{example}
	
	We now turn to the investigation of the spectrum of maximal dissipative extensions
	of the relation $\mathcal L_0$.
	
	If $\mathcal L$ is such an extension, then, as is known {\color{black}\cite{2}}, $
	\sigma(\mathcal L)\subseteq
	\mathbb C_+\cup\mathbb R^1.
	$
	
	\begin{theorem}\label{theorem2}  
		Let the relation $\mathcal L$ be a dissipative
		extension of the relation $\mathcal L_0$ generated by
		a nondegenerate $\mathcal Q$-nonnegative matrix pair
		$(A,B)$. Then the spectrum of the relation $\mathcal L$ is
		discrete:
		$
		\sigma(\mathcal L)=\sigma_d=K,
		$
		where
		\begin{align}\notag
			K
			&=\{\lambda\in\mathbb C\mid
			\det(X_\lambda(b)A-B)=0\}\\
			&=\{\lambda\in\mathbb C\mid
			\det(A_1^*X_{\bar\lambda}(b)-B_1^*)=0\}.
			\label{30}
		\end{align}
		
		For $\lambda\notin K$, $f(t)\in L_W^2(a,b)$, the resolvent is
		\begin{multline}
			((\mathcal L-\lambda)^{-1}f)(t)
			\\=
			\int_a^b X_\lambda(t)
			\left\{
			M(\lambda)
			-\frac{1}{2}\operatorname{sgn}(\tau-t)
			(iQ(a))^{-1}
			\right\}
			X_{\bar\lambda}^*(\tau)W(\tau)f(\tau)\,d\tau,
			\label{31}
		\end{multline}
		where
		\begin{gather}
			M(\lambda)=
			-\frac12
			\left(A+X_\lambda^{-1}(b)B\right)
			\left(A-X_\lambda^{-1}(b)B\right)^{-1}
			(iQ(a))^{-1},
			\label{32}
			\\
			\begin{aligned}
				M(\lambda)=
				-\frac12(iQ(a))^{-1}
				\left(
				B_1^*X_{\bar\lambda}^{*-1}(b)-A_1^*
				\right)^{-1}
				\left(
				B_1^*X_{\bar\lambda}^{*-1}(b)+A_1^*
				\right).
			\end{aligned}
			\label{33}
		\end{gather}
		Here $(A_1,B_1)$ is an arbitrary nondegenerate matrix pair
		$\mathcal Q$-orthogonal to the matrix pair $(A,B)$.
	\end{theorem}
	
	\begin{proof}
		The second equality in {\color{black}\eqref{30}} follows from
		the equivalence of boundary conditions in forms {\color{black}\eqref{9}} and
		{\color{black}\eqref{10}} and from equality {\color{black}\eqref{13}}.
		
		The set $K$ of eigenvalues of the relation $\mathcal L$
		has no finite limit points, since
		$\det(X_\lambda(b)A-B)\not\equiv0$.
		Indeed, if 
		$\det(X_\lambda(b)A-B)\equiv0$, then
		$
		\sigma(\mathcal L)=\mathbb C
		$, which is impossible due to the dissipativity of the relation
		$\mathcal L$.
		
		Using {\color{black}\eqref{13}}, it is easy to verify that the right-hand side
		of {\color{black}\eqref{31}}, {\color{black}\eqref{32}}, for
		$\lambda\notin K$, $\forall f(t)\in L_W^2(a,b)$, is a solution
		of the boundary value problem obtained by adjoining to the equation
		\begin{gather*}
			l[x]-H(t)x-\lambda W(t)x=W(t)f(t)
		\end{gather*}
		the boundary condition in form {\color{black}\eqref{9}}, and hence also the boundary condition
		in form {\color{black}\eqref{10}}.
		
		The equality $M(\lambda)$ {\color{black}\eqref{32}} $=M(\lambda)$ {\color{black}\eqref{33}} follows
		from 
		$\mathcal Q$-orthogonality of pairs $(A,B)$	
		and $(A_1,B_1)$ and from identity {\color{black}\eqref{13}}.
		
		It is also easy to prove that the right-hand-side 
		of the equality {\color{black}\eqref{31}}  defines for
		$\lambda\notin K$  bounded operators in $L_W^2(a,b)$,
		whence follows the first part of equality {\color{black}\eqref{31}} and the equality
		$
		\sigma(\mathcal L)=\sigma_d.
		$
		The theorem is proved.
	\end{proof}
	
	It is clear that the geometric multiplicity of eigenvalues
	of the relation $\mathcal L$ does not exceed $m$.
	The following remark refines this fact in the case when
	the boundary condition generating the relation $\mathcal L$
	is separated.
	
	\begin{remark}\label{remark1}\itshape 
		Let the boundary condition generating the extension $\mathcal L$ of the relation
		$\mathcal L_0$ be separated.
		Then the geometric multiplicity of any eigenvalue
		of the relation $\mathcal L$ does not exceed
		$
		\min\{n_+,n_-\},
		$
		where $n_+$ ($n_-$) is the number of positive
		(negative) eigenvalues of the coefficient $Q(t)$
		of the expression $l[x]$ {\color{black}\eqref{1}}.
		
		Indeed, denote by $L_a$ ($L_b$) the subspace
		of values at the point $a$ ($b$) of eigenfunctions corresponding
		to some eigenvalue. Then, by virtue of {\color{black}\eqref{9}}, {\color{black}\eqref{18}},
		the subspace $L_a$ ($L_b$) is
		$Q(a)$-nonpositive
		($Q(b)$-nonnegative).
		
		Consequently (see, for example, {\color{black}\cite{1a}}),
		$
		\dim L_a\leq n_-,
		\ 
		\dim L_b\leq n_+.
		$
		The remark is proved.
	\end{remark}
	\begin{corollary}\label{corollary2} 
		Let the coefficient $Q(t)$ in the expression $l[x]$ {\color{black}\eqref{1}} be
		definite. Then the spectrum of every maximal dissipative extension
		of the relation $\mathcal L_0$ generated by separated
		boundary conditions is empty.
	\end{corollary}
	
	However, this fact can be derived directly from {\color{black}Lemma \ref{lemma4}}.
	Indeed, if $Q(t)>0$ ($Q(t)<0$), then
	$P_+=I_m$ ($P_-=I_m$), and by this lemma $K_+=0$.
	Thus the boundary condition generating the dissipative extension
	has the form
	\begin{gather*}
		x(a)=0,\qquad x(b)=\Gamma_bh
		\qquad
		\left(
		x(a)=\Gamma_ah,\qquad x(b)=0
		\right),
	\end{gather*}
	and therefore such an extension has no nontrivial eigenfunctions.
	
	In connection with this fact, we note that 
	the boundary value problem {\color{black}\eqref{2}}, {\color{black}\eqref{9}} in the self-adjoint case may
	have no eigenvalues or only finitely many eigenvalues.
	
	\begin{example}\label{example2}	
		Let us consider the following equation
		\begin{gather}
			\label{34*}
			\begin{pmatrix}0 & -1\\1 & 0 \end{pmatrix}x'=\lambda W(t)x,\quad 0\le t\le 2,
		\end{gather}
		where 	
		\begin{gather}
			\label{35*}
			W(t)=\begin{pmatrix}1 & 0\\0& 0 \end{pmatrix}\text{ if }0\le t<1,\quad
			W(t)=\begin{pmatrix}0 & 0\\0& 1 \end{pmatrix}\text{ if }1\le t<2
		\end{gather}
		satisfies condition \eqref{3}.
		
		Let us consider for equation {\color{black}\eqref{34*}}, {\color{black}\eqref{35*}}
		three self-adjoint boundary value problems with {\color{black}\eqref{9}}-type boundary conditions with
		\begin{gather}
			\label{36*}
			A=\begin{pmatrix}0 & 0\\1& 0 \end{pmatrix},\quad
			B=\begin{pmatrix}0 & 1\\0& 0 \end{pmatrix},\\
			\label{36**}
			A=\begin{pmatrix}0 & 0\\1& 0 \end{pmatrix},\quad
			B=\begin{pmatrix}0 & 0\\0& 1 \end{pmatrix}
		\end{gather}
		and 
		\begin{gather}
			\label{37*}
			A=I_2,\quad 
			B=e^{e\theta} I_2, \ 0\le \theta<2\pi.
		\end{gather}
		
		Boundary value problem {\color{black}\eqref{34*}}, {\color{black}\eqref{35*}}, {\color{black}\eqref{9}}, {\color{black}\eqref{36*}} has no eigenvalues.
		
		Boundary value problem {\color{black}\eqref{34*}}, {\color{black}\eqref{35*}}, {\color{black}\eqref{9}}, {\color{black}\eqref{36**}} has only one eigenvalue $\lambda=0$.
		
		Boundary value problem {\color{black}\eqref{34*}}, {\color{black}\eqref{35*}}, {\color{black}\eqref{9}}, {\color{black}\eqref{37*}} has only two eigenvalues
		$\lambda=\pm2\sin{\theta\over 2}$,
		which merge at $\theta=0$ to form a double eigenvalue.
	\end{example}

	Conditions for nonemptiness of the spectrum of some such problems, as well as
	conditions for infiniteness of their spectrum, are given in {\color{black}\cite{3,6,22,23}}.

	\section{Generalization of M.G. Krein's theorem}
	\label{section3}
	
	Consider the boundary value problem for a canonical system
	containing the spectral parameter linearly,
	\begin{gather}
		iJx'=\lambda W(t)x,\qquad a\leq t\leq b,
		\label{34}
	\end{gather}
	where the $m\times m$ matrices satisfy\footnote{As is known {\color{black}\cite{13}}, condition {\color{black}\eqref{35}} is equivalent to condition {\color{black}\eqref{3}},
		in which $W(t)=H(t)$.}
	\begin{gather}
		J=J^*=J^{-1},
		\notag\\
		W(t)\in L^1_{\mathrm{loc}},\qquad
		W(t)\geq 0,\qquad
		\int_a^b W(t)\,dt>0,
		\label{35}
	\end{gather}
	with self-adjoint boundary conditions
	\begin{gather}
		\exists\,0\ne h=h(\lambda)\in\mathfrak{H}:
		\qquad
		x(a)=Ah,\qquad x(b)=Bh,
		\label{36}
	\end{gather}
	where the $m\times m$ matrices $A$ and $B$ are such that
	\begin{gather}
		A^*A+B^*B>0,\qquad
		A^*JA=B^*JB,
		\label{37}
	\end{gather}
	i.e. the matrix pair $(A,B)$ is nondegenerate and
	$\mathcal Q=\operatorname{diag}(-J,J)$-neutral.
	
	As is known (see, for example, {\color{black}\cite{6}}, {\color{black}\cite{22}}), the spectrum of problem
	{\color{black}\eqref{34}}--{\color{black}\eqref{37}} is real and discrete.
	The eigenvalues coincide with the roots of the equation
	
	\begin{gather}
		\det\bigl(X_\lambda(b)A-B\bigr)=0.
		\label{38}
	\end{gather}

	The following important theorem is due to M.G. Krein.
	
	\begin{theorem}[{\color{black}\cite{6}}, {\color{black}\cite{14}}]\label{theorem3} 
		The multiplicity of every eigenvalue of the boundary value problem
		{\color{black}\eqref{34}}--{\color{black}\eqref{37}} coincides with its multiplicity as a root of equation {\color{black}\eqref{38}}.
		\footnote{We note that in {\color{black}\cite{6}}, {\color{black}\cite{14}} the boundary condition for system {\color{black}\eqref{34}}
			is written not in the form {\color{black}\eqref{36}}, {\color{black}\eqref{37}}, but in an equivalent form.}
	\end{theorem}
	\medskip
	
	Below we give a generalization of M.G. Krein's theorem to system {\color{black}\eqref{1}}
	with a nonlinearly occurring spectral parameter, and also to a boundary value
	problem for this system with several types of boundary conditions
	depending on $\lambda$.
	
	In what follows, it is assumed that for the matrix function
	$H_\lambda(t)=H_{\bar\lambda}^*(t)$ in equation {\color{black}\eqref{1}}
	the following two conditions hold:
	
	\medskip
	
	$1.$ There exist on the interval $[a,b]$ a set $\mathcal E$
	of full measure, and on the real axis an interval $\Lambda$ such
	that: 
	
	(i) $\forall t\in\mathcal E$ $H_\lambda(t)$ depends analytically
	on
	\begin{gather*}
		\lambda\in\mathcal A
		=
		\mathbb C_+\cup\mathbb C_-\cup\Lambda
		\notag
	\end{gather*}
	and the weight
	\begin{gather*}
		W_\lambda(t)
		=
		\frac{\operatorname{Im}H_\lambda(t)}
		{\operatorname{Im}\lambda}
		\geq 0,
		\qquad
		\operatorname{Im}\lambda\ne0;
		\notag
	\end{gather*}
	
	(ii) $\forall\lambda\in\mathcal A$:
	$H_\lambda(t)\in L^1_{\mathrm{loc}}$.
	\medskip
	
	$2.$ There exists $\lambda_0\in\mathcal A$ such that
	
	\begin{gather}
		\int_a^b
		X_{\lambda_0}^*(t)
		W_{\lambda_0}(t)
		X_{\lambda_0}(t)\,dt>0,
		\label{39}
	\end{gather}
	where $X_\lambda(t)$ is a matrix solution of equation {\color{black}\eqref{1}}
	such that $X_\lambda(a)=I_m$, and for 
	$t\in\mathcal E$, $\lambda\in\Lambda$ the weight
	$W_\lambda(t)
	\overset{\mathrm{def}}{=}
	W_{\lambda\pm i0}(t)
	=\dot H_\lambda(t)(\in L^1_{\mathrm{loc}}\ \text{{\color{black}\cite{10}}})$, where
	$\dot H_\lambda(t) =\frac{\partial H_\lambda(t)}{\partial\lambda}
	.
	$
	
	As it is shown in {\color{black}\cite{10}}, the fulfillment 
	of condition {\color{black}\eqref{39}} implies 
	its fulfillment with $\lambda_0$
	replaced by $\forall \lambda\in \mathcal A.$
	
	We note that from
	$H_\lambda(t)=H_{\bar\lambda}^*(t)$   it follows that
	\begin{gather}
		X_{\bar\lambda}^*(t)Q(t)X_\lambda(t)=Q(a),\quad
		\lambda\in\mathcal A.
		\label{40}
	\end{gather}
	
	We give examples of a coefficient $H_\lambda(t)$ containing
	$\lambda$ nonlinearly and satisfying conditions 1, 2.
	
	\begin{example}\label{example3}
		Let the $m\times m$ matrix function
		$F(t)=F^*(t)$ be measurable for $t\in[a,b]$,
		and let the $m\times m$ matrix function $N(\lambda)=N^*(\bar\lambda)$ be
		strict Nevanlinna. 
		
		Suppose there exist 
		a set $\mathcal E$ of full measure on the interval $[a,b]$
		and
		an interval $\Lambda\subset\mathbb R^1$
		such that $N(\lambda)$ depends analytically on $\lambda\in\Lambda$
		and there exists $\delta>0$ such that
		\begin{gather*}
			\|(F(t)-N(\lambda))h\|\geq\delta\|h\|,
			\qquad
			t\in {\mathcal E},\quad \lambda\in\Lambda,\quad h\in \mathfrak{H}.
		\end{gather*}
		Then in system {\color{black}\eqref{1}} the matrix function
		\begin{gather}
			H_\lambda(t)
			=
			\bigl(F(t)-N(\lambda)\bigr)^{-1}
			\notag
		\end{gather}
		satisfies conditions 1, 2.
	\end{example}
	
	\begin{example}\label{example4}
		Consider system {\color{black}\eqref{1}} of the form
		\begin{gather}
			iQx'=H_\lambda(t)x,
			\qquad
			a\leq t\leq b
			\label{41}
		\end{gather}
		with constant coefficient $Q=Q^*$ and with
		\begin{gather}
			H_\lambda(t)
			=
			\lambda \mathcal H(t)
			+
			\frac{\mathcal H_1(t)}{f(t)-n(\lambda)},
			\label{42}
		\end{gather}
		where
		$0\leq \mathcal H(t)\in L^1_{\mathrm{loc}},
		\
		0\le \mathcal H_1(t)\in L^1_{\mathrm{loc}},$
		\begin{gather}
			\int_a^b\bigl(\mathcal H_0(t)+\mathcal H_1(t)\bigr)\,dt>0,
			\label{43}
		\end{gather}
		the scalar real function $f(t)$ be measurable
		for $t\in[a,b]$, and  the scalar function $n(\lambda)=\bar n(\bar\lambda)$ be
		Nevanlinna. 
		
		Suppose there exist a set $\mathcal E$ of full measure on the interval $[a,b]$ and an interval
		$\Lambda\subset\mathbb R^1$ such that $n(\lambda)$ depends analytically
		on $\lambda\in\Lambda$ and there exists $\delta>0$ such that
		\begin{gather}
			|f(t)-n(\lambda)|\geq\delta,
			\qquad
			t\in {\mathcal E},\  \lambda\in\Lambda.
			\notag
		\end{gather}
		
		Then in system {\color{black}\eqref{41}}, $H_\lambda(t)$ given by {\color{black}\eqref{42}} satisfies
		conditions 1, 2.
		
		We note that, under all the remaining conditions, condition {\color{black}\eqref{43}}
		is necessary and sufficient for inequality {\color{black}\eqref{39}} to hold for system {\color{black}\eqref{41}}.
		In the case $\mathcal H_1(t)=0$, this fact was established in {\color{black}\cite{13}}.
	\end{example}
	
	\begin{example}\label{example5}
		A simple example of a matrix function $H_\lambda(t)=H^*_{\bar\lambda}(t)$ that is Nevanlinna
		with respect to $\lambda$ and for which there do not exist a set $\mathcal E$
		and an interval $\Lambda$ from condition 1 is
		\begin{gather}
			H_\lambda(t)
			=
			\frac{1}
			{\operatorname{ctg}\!\left(
				\pi\frac{t-a}{b-a}
				\right)-\lambda}\,I_m.
			\notag
		\end{gather}
	\end{example}
	
	We now describe the matrix pairs by means of which
	boundary conditions depending on $\lambda$ will be written.
	
	Let a pair of $m\times m$ matrix functions $A(\lambda)$,
	$B(\lambda)$ satisfy the following conditions
	(cf. {\color{black}\cite{16}}, {\color{black}\cite{17}}):
	
	\medskip
	
	$1.$ $A(\lambda)$, $B(\lambda)$ are meromorphic for
	$\operatorname{Im}\lambda\ne0$.
	
	$2.$ At points of holomorphy for
	$\operatorname{Im}\lambda\ne0$
	\footnote{Condition {\color{black}\eqref{44}} may fail at isolated points.}
	\begin{gather}
		A^*(\lambda)A(\lambda)
		+
		B^*(\lambda)B(\lambda)>0,
		\label{44}
		\\
		(\operatorname{Im}\lambda)
		\left[
		A^*(\lambda)Q(a)A(\lambda)
		-
		B^*(\lambda)Q(b)B(\lambda)
		\right]\geq0.
		\label{45}
	\end{gather}
	
	$3.$ There exists an interval $\Lambda_1\subseteq\Lambda$,
	at each point of which the matrix functions $A(\lambda)$,
	$B(\lambda)$ are analytic and
	\begin{gather}
		A^*(\lambda)A(\lambda)
		+
		B^*(\lambda)B(\lambda)>0,
		\qquad
		\lambda\in\Lambda_1,
		\label{46}
		\\
		A^*(\lambda)Q(a)B(\lambda)
		-
		B^*(\lambda)Q(b)B(\lambda)=0,
		\qquad
		\lambda\in\Lambda_1.
		\label{47}
	\end{gather}
	
	We note that if condition {\color{black}\eqref{47}} is satisfied, then fulfillment
	of inequality {\color{black}\eqref{45}} for
	$\operatorname{Im}\lambda>0$
	($\operatorname{Im}\lambda<0$)
	implies its fulfillment for
	$\operatorname{Im}\lambda<0$
	($\operatorname{Im}\lambda>0$).
	
	Indeed, since at points of holomorphy
	\begin{gather}
		A^*(\bar\lambda)Q(a)A(\lambda)
		-
		B^*(\bar\lambda)Q(b)B(\lambda)=0,
		\label{48}
	\end{gather}
	by virtue of {\color{black}\eqref{47}}, the subspace
	\begin{gather}
		\left\{
		A(\bar\lambda)h\oplus B(\bar\lambda)h
		\mid h\in\mathfrak{H}
		\right\}
		\notag
	\end{gather}
	for $\operatorname{Im}\lambda>0$
	($\operatorname{Im}\lambda<0$)
	is $\mathcal Q$-orthogonal to a maximal
	$\mathcal Q$-nonpositive
	($\mathcal Q$-nonnegative) subspace,
	and hence is $\mathcal Q$-nonnegative
	($\mathcal Q$-nonpositive).

	The following lemma gives a description of pairs of matrix functions
	$A(\lambda)$, $B(\lambda)$ satisfying conditions 1--3.
	
	\begin{lemma}\label{lemma5}
		Let the matrix pair $(A(\lambda),B(\lambda))$ satisfy
		conditions 1--3.
		
		Then there exist a contraction $K(\lambda)$ depending analytically on
		$\lambda\in\mathbb C_+\cup\Lambda_1$,
		which is unitary for $\lambda\in\Lambda_1$, and a matrix function
		$S(\lambda)$ meromorphic  for $\operatorname{Im}\lambda\ne0$,
		which is analytic and nondegenerate for $\lambda\in\Lambda_1$,
		such that
		\begin{gather}
			A(\lambda)=
			\begin{cases}
				\Gamma_a
				\bigl(P_+ +P_-K(\lambda)\bigr)S(\lambda),
				&
				\lambda\in\mathbb C_+\cup\Lambda_1,
				\\[1ex]
				\Gamma_a
				\bigl(P_+K^*(\bar\lambda)+P_-\bigr)
				K^{*-1}(\bar\lambda)S(\lambda),
				&
				\lambda\in\mathbb C_-\cup\Lambda_1,
			\end{cases}
			\label{49}
			\\
			B(\lambda)=
			\begin{cases}
				\Gamma_b
				\bigl(P_+K(\lambda)-P_-\bigr)S(\lambda),
				&
				\lambda\in\mathbb C_+\cup\Lambda_1,
				\\[1ex]
				\Gamma_b
				\bigl(P_+-P_-K^*(\bar\lambda)\bigr)
				S(\lambda)K^{*-1}(\bar\lambda)S(\lambda),
				&
				\lambda\in\mathbb C_-\cup\Lambda_1.
			\end{cases}
			\label{50}
		\end{gather}
	\end{lemma}
	
	The proof of the lemma follows from {\color{black}Lemma~\ref{lemma1}}.
	
	An example of the parametrization {\color{black}\eqref{49}}, {\color{black}\eqref{50}} of a matrix pair
	defining a coupled boundary condition is given below in {\color{black}Example \ref{example7}}.
	
	We note that a completely different parametrization by means of
	analytic contractions of meromorphic matrix pairs was obtained
	in {\color{black}\cite{16}}\footnote{In {\color{black}\cite{16}} this parametrization uses the radii of Weyl disks.} 
	for $Q(t)=J$.
	
	We also note that, analogously to the parametrization of maximal dissipative relations
	obtained in {\color{black}Section~\ref{section1}}, one can, starting from the parametrization {\color{black}\eqref{49}}, {\color{black}\eqref{50}}
	of holomorphic pairs, obtain a parametrization of Nevanlinna pairs.
	A different approach to the parametrization of Nevanlinna pairs was developed in {\color{black}\cite{2}}.

	Consider now the boundary value problem
	\begin{gather}
		l[x]=H_\lambda(t)x,\qquad a\leq t\leq b,
		\label{51}
		\\\exists\, 0\ne h=h(\lambda)\in\mathfrak{H}:
		\qquad
		x(a)=A(\lambda)h,\qquad
		x(b)=B(\lambda)h,
		\label{52}
	\end{gather}
	where $H_\lambda(t)=H_{\bar\lambda}^*(t)$ satisfies conditions 1, 2,
	and $A(\lambda)$, $B(\lambda)$ satisfy conditions 1, 2, 3.
	\footnote{
		We note that problem {\color{black}\eqref{51}}, {\color{black}\eqref{52}} with entire $A(\lambda)$, $B(\lambda)$
		was studied in {\color{black}\cite{20}} for system {\color{black}\eqref{2}} corresponding to the scalar
		symmetric real equation $m[y]=\lambda y$
		of even order. For $A(\lambda)$, $B(\lambda)$ depending analytically
		on $\lambda\notin\mathbb R^1$, problem {\color{black}\eqref{51}}, {\color{black}\eqref{52}}
		was studied in {\color{black}\cite{17}} when $Q(t)=J$, and in {\color{black}\renewcommand{\citepunct}{,}\cite{10,12}} when
		$\dim\mathfrak{H}=\infty$. In {\color{black}\cite{20}}, {\color{black}\cite{12}} a connection between
		problems {\color{black}\eqref{2}}, {\color{black}\eqref{52}} and the corresponding  generalized resolvents was established.
		Such connection was also considered in {\color{black}\cite{2a}}. 
		(We note that in {\color{black}\cite{2a}}, {\color{black}\cite{17}}, {\color{black}\cite{20}} the boundary condition for the system {\color{black}\eqref{2}} is written in equivalent to {\color{black}\eqref{52}} form.)
	}
	
	The eigenvalues of problem {\color{black}\eqref{51}}, {\color{black}\eqref{52}} are real
	and have no limit points inside $\Lambda_1$.
	
	Indeed, if $\lambda_0$ is a complex eigenvalue
	and $h_0=h(\lambda_0)$ is the corresponding nonzero
	vector from boundary condition {\color{black}\eqref{52}}, then
	\begin{gather}
		\frac{
			h_0^*
			\left[
			B^*(\lambda_0)Q(b)B(\lambda_0)
			-
			A^*(\lambda_0)Q(a)A(\lambda_0)
			\right]
			h_0
		}{
			\operatorname{Im}\lambda_0
		}
		=
		2 h_0^*
		\int_a^b
		X_{\lambda_0}^*(t)
		W_{\lambda_0}(t)
		X_{\lambda_0}(t)\,dt\,
		h_0,
		\notag
	\end{gather}
	which contradicts inequalities {\color{black}\eqref{39}}, {\color{black}\eqref{45}}.
	
	On the other hand, the eigenvalues lying in the interval
	$\Lambda_1$ coincide with the roots of the equation
	\begin{gather}
		D(\lambda)
		=
		\det\left(
		X_\lambda(b)A(\lambda)-B(\lambda)
		\right)
		=0.
		\label{53}
	\end{gather}
	lying in this interval. Since $D(\lambda)\not\equiv 0$ for
	$\operatorname{Im}\lambda\ne0$, the eigenvalues have no
	limit points inside $\Lambda_1$.
	
	In the proof of {\color{black}Theorem \ref{theorem4}} we shall need the following fact.
	
	For those nonreal $\lambda$ which are not poles of
	$A(\lambda)$, $B(\lambda)$ and for which condition {\color{black}\eqref{44}} does not fail,
	define the matrix function
	\begin{gather}
		M(\lambda)
		=
		-\frac12
		\left(
		A(\lambda)+X_\lambda^{-1}(b)B(\lambda)
		\right)
		\left(
		A(\lambda)-X_\lambda^{-1}(b)B(\lambda)
		\right)^{-1}
		(iQ(a))^{-1}.
		\label{54}
	\end{gather}
	
	It follows from {\color{black}\eqref{40}}, {\color{black}\eqref{48}} that
	$
	M(\lambda)=M^*(\bar\lambda).
	$
	
	\begin{lemma}\label{lemma6}
		(cf. {\color{black}\cite{1}}, {\color{black}\cite{10}}, {\color{black}\cite{17}}).
		The matrix function $M(\lambda)$ {\color{black}\eqref{54}} is a Nevanlinna function,
		i.e. $M(\lambda)$ is analytic for nonreal $\lambda$\footnote{
			The nonreal poles of the matrix functions $A(\lambda)$,
			$B(\lambda)$ and those $\lambda$ for which condition {\color{black}\eqref{44}} fails
			are removable singularities of $M(\lambda)$ {\color{black}\eqref{54}}.
		}
		and
		\begin{gather}
			\frac{\operatorname{Im}M(\lambda)}
			{\operatorname{Im}\lambda}
			\geq0,
			\qquad
			\operatorname{Im}\lambda\ne0.
			\notag
		\end{gather}
	\end{lemma}
	
	\begin{proof}
		By virtue of {\color{black}\eqref{49}}, {\color{black}\eqref{50}}, for
		$\operatorname{Im}\lambda>0$ the function $M(\lambda)$ {\color{black}\eqref{54}} can be written as
		\begin{gather}
			M(\lambda)
			=
			-\frac12
			\left(
			\mathcal A(\lambda)+X_\lambda^{-1}(b)\mathcal B(\lambda)
			\right)
			\left(
			\mathcal A(\lambda)-X_\lambda^{-1}(b)\mathcal B(\lambda)
			\right)^{-1}
			(iQ(a))^{-1},
			\qquad
			\operatorname{Im}\lambda>0,
			\label{55}
		\end{gather}
		where
		\begin{gather}
			\mathcal A(\lambda)
			=
			\Gamma_a\left(P_++P_-K(\lambda)\right),
			\qquad
			\mathcal B(\lambda)
			=
			\Gamma_b\left(P_+K(\lambda)-P_-\right).
			\notag
		\end{gather}
		
		From representation {\color{black}\eqref{55}} we obtain that for
		$\operatorname{Im}\lambda>0$
		\begin{multline*}
			{\operatorname{Im}M(\lambda)\over 
				\operatorname{Im} \lambda }
			={} 
			Q^{-1}(a)
			\left(
			\mathcal{A}^*(\lambda)
			-
			\mathcal{B}^*(\lambda)X_\lambda^{*-1}(b)
			\right)^{-1}
			\\
			\times
			\Bigg[
			\frac{\mathcal{A}^*(\lambda)Q(a)\mathcal{A}(\lambda)
				-
				\mathcal{B}^*(\lambda)Q(b)\mathcal{B}(\lambda)}{2\operatorname{Im}M(\lambda)}
			+ 
			\mathcal{B}^*(\lambda)X_\lambda^{*-1}(b)
			\int_a^b
			X_\lambda^*(t)W_\lambda(t)X_\lambda(t)\,dt
			\,X_\lambda^{-1}(b)\mathcal{B}(\lambda)
			\Bigg]
			\\
			\times
			\left(
			\mathcal{A}(\lambda)
			-
			X_\lambda^{-1}(b)\mathcal{B}(\lambda)
			\right)^{-1}Q^{-1}(a).
		\end{multline*}
		Hence, by virtue of {\color{black}\eqref{39}}, {\color{black}\eqref{45}}, we obtain
		$\operatorname{Im}M(\lambda)\geq0$ for
		$\operatorname{Im}\lambda>0$.
		
		Since $M(\bar\lambda)=M^*(\lambda)$, the lemma is proved.
	\end{proof}
	
	Let $\lambda=\mu$ be a point of holomorphy 
	of matrix pair $A(\lambda),\, B(\lambda)$.
	We say that boundary condition {\color{black}\eqref{52}}
	\emph{is separated} in the point $\mu$ if
	\begin{gather*}
		\frac{A^*(\mu)Q(a)A(\mu)}{\mathrm{Im}\mu}\ge 0,\ 
		\frac{B^*(\mu)Q(b)B(\mu)}{\mathrm{Im}\mu}\le 0,\ \mathrm{Im}\mu\not=0,\\
		{A^*(\mu)Q(a)A(\mu)}= 0,\ 
		{B^*(\mu)Q(b)B(\mu)}= 0,\ \mathrm{Im}\mu =0,\\
	\end{gather*}
	
	\begin{theorem}\label{theorem4} 
		The multiplicity of every eigenvalue
		$\lambda_0\in\Lambda_1$ of boundary value problem {\color{black}\eqref{51}}, {\color{black}\eqref{52}}
		is equal to its multiplicity as a root of equation {\color{black}\eqref{53}}, provided
		one of the following conditions is satisfied:
		
		$1.$ The boundary condition {\color{black}\eqref{52}} does not depend on $\lambda$, i.e.
		\begin{gather}
			A(\lambda)=A,\qquad B(\lambda)=B
			\label{56}
		\end{gather}
		{\rm (in this case $\Lambda_1=\Lambda$)}.
		
		$2.$ Boundary condition {\color{black}\eqref{52}} is coupled at $\lambda=\lambda_0$, i.e.
		\begin{gather}
			\det A(\lambda_0)\ne0
			\text{ or }
			\det B(\lambda_0)\not=0,
			\label{57}
		\end{gather}
		and, consequently, by virtue of {\color{black}\eqref{47}} both determinants are non-zero.
		
		$3.$
		\begin{gather}
			\det\left(
			X_{\lambda_0}(b)A(\lambda_0)+B(\lambda_0)
			\right)\ne0.
			\label{58}
		\end{gather}
		
		$4.$ The boundary condition {\color{black}\eqref{52}} is separated at the points of holomorphy of the matrix
		pair $(A(\lambda),B(\lambda))$, and therefore
		\begin{gather}
			A^*(\lambda)Q(a)A(\lambda)=0,
			\qquad
			B^*(\lambda)Q(b)B(\lambda)=0,
			\qquad
			\lambda\in\Lambda_1.
			\label{59}
		\end{gather}
		{\rm(By {\color{black}Corollary \ref{corollary1}}, this is possible if and only if
			the number of positive eigenvalues of the coefficient
			$Q(t)$ in equation {\color{black}\eqref{1}} is equal to the number of negative ones.)}
	\end{theorem}
	
	\begin{proof}
		Let the defect of the matrix
		\begin{gather}
			X_{\lambda_0}(b)A(\lambda_0)-B(\lambda_0)
			\notag
		\end{gather}
		be equal to $d_0$, and let the multiplicity of $\lambda_0$ as a root of equation {\color{black}\eqref{53}}
		be equal to $d$. It is necessary to prove that $d_0=d$.
		
		$1.$ Analogously to the first part of the proof of Theorem 3.4 in {\color{black}\cite{14}},
		we obtain that in a neighborhood of the point $\lambda_0$
		\begin{gather}
			\begin{aligned}
				\left(
				X_\lambda(b)A -B 
				\right)^{-1}
				={}&
				U(\lambda)
				\operatorname{diag}
				\left\{
				\frac1{v_1(\lambda)},\ldots,
				\frac1{v_{d_0}(\lambda)},1,\ldots,1
				\right\}
				V(\lambda),
			\end{aligned}
			\label{59a}
		\end{gather}
		where the matrix functions $U(\lambda)$, $V(\lambda)$ are analytic
		at the point $\lambda_0$,
		$
		\det U(\lambda)=\det V(\lambda)=1
		$
		in a neighborhood of the point $\lambda_0$, and
		$v_j(\lambda)$, $j=1,\ldots,d_0$, are scalar functions analytic
		at the point $\lambda_0$ such that
		$v_j(\lambda_0)=0$.
		
		Write the matrix function $M(\lambda)$ {\color{black}\eqref{54}}, {\color{black}\eqref{56}} in the following form
		\begin{gather}
			M(\lambda)
			=
			\left(
			\frac12 I_m
			-
			A 
			\left(
			X_\lambda(b)A -B 
			\right)^{-1}
			X_\lambda(b)
			\right)
			(iQ(a))^{-1}.
			\label{60a}
		\end{gather}
		
		Since, by {\color{black}Lemma \ref{lemma6}}, the matrix function $M(\lambda)$ is a
		Nevanlinna function, it can have only a pole of first order.
		Therefore, for $\det A\ne0$, {\color{black}\eqref{59a}}, {\color{black}\eqref{60a}} imply the validity
		of the theorem in case 1, since in a neighborhood of $\lambda_0$
		\begin{gather}
			D(\lambda)
			=
			\prod_{j=1}^{d_0}v_j(\lambda).
			\label{60b}
		\end{gather}
		
		To prove the theorem in case 1 for $\det A=0$,
		we perform a limiting transition from the case $\det A\ne0$ to the case
		$\det A=0$.
		
		Both representations given
		in formulas {\color{black}\eqref{7}} hold simultaneously. We shall use the first of them. In it the matrix
		$K_+$ is unitary.
		
		Choose the matrices $\Gamma_a$, $\Gamma_b$ in {\color{black}\eqref{4}} so that
		{\color{black}\eqref{19}} holds. Then
		\begin{gather}
			A
			=
			\Gamma_a
			\begin{pmatrix}
				k_p & *\\
				0 & I_q
			\end{pmatrix}
			S,
			\notag
		\end{gather}
		where $k_p$ is the corresponding square block of the matrix
		\begin{gather}
			K_+
			=
			\begin{pmatrix}
				k_p & *\\
				* & *
			\end{pmatrix}.
			\notag
		\end{gather}
		Here and below, blocks that are of no interest to us are denoted by $*$.
		
		Consequently,
		\begin{gather}
			\det A=\det k_p\,\det(\Gamma_aS),
			\qquad
			\det(\Gamma_aS)\ne0.
			\notag
		\end{gather}
		Set
		\begin{gather}
			K_+(\varepsilon)
			=
			e^{i\varepsilon G}
			=
			\begin{pmatrix}
				k_p(\varepsilon) & *\\
				* & *
			\end{pmatrix},
			\qquad
			K_+(1)=K_+,
			\qquad
			k_p(1)=k_p.
			\notag
		\end{gather}
		Since the block $k_p(\varepsilon)$ depends analytically on $\varepsilon$ and
		$k_p(0)=I_p$, we have $\det k_p(\varepsilon)\ne0$ in some punctured
		neighborhood of the point $\varepsilon=1$.
		
		Consider now the boundary value problem
		\begin{gather}
			l[x]=H_\lambda(t)x,
			\qquad
			a\leq t\leq b,
			\label{60}
			\\                     
			\exists\,0\ne h(\lambda,\varepsilon)\in\mathfrak{H}:
			\qquad
			x(a)=A(\varepsilon)h,\qquad
			x(b)=B(\varepsilon)h,
			\label{61}
		\end{gather}
		where the matrix pair $(A(\varepsilon),B(\varepsilon))$ is obtained from the pair
		$(A,B)$ in {\color{black}\eqref{7}}, {\color{black}\eqref{8}} by replacing in it the unitary matrix $K_+$
		by the matrix-function $K_+(\varepsilon)$, which is unitary for $\varepsilon\in\mathbb R^1$.
		
		Therefore the matrix functions $A(\varepsilon)$, $B(\varepsilon)$ depend analytically
		on $\varepsilon$, and $\det A(\varepsilon)\ne0$ in some punctured
		neighborhood of the point $\varepsilon=1$.
		
		Let $\lambda_0\in\Lambda_1$ be a root of multiplicity $d$ of equation {\color{black}\eqref{53}}.
		Then, by a lemma from {\color{black}\cite[Chapt.~III, Sect.~1.5]{22}}, there exist $d$ analytic at the point
		$\varepsilon=1$ roots
		$\lambda_j(\varepsilon)\in\mathbb R^1$,
		$j=1,\ldots,d$  of the equation
		\begin{gather}
			\det\left(
			X_{\lambda_j(\varepsilon)}(b)A(\varepsilon)-B(\varepsilon)
			\right)=0,
			\notag
		\end{gather}
		such that $\lambda_j(1)=\lambda_0$.
		By what has already been proved, {\color{black}Theorem \ref{theorem4}} is valid for these roots
		in some punctured neighborhood of $\varepsilon=1$.
		
		Suppose first that these roots are pairwise distinct near the point
		$\varepsilon=1$. The normalized eigenvectors
		$f_j(\varepsilon)$ of the matrix-function
		\begin{gather}
			X_{\lambda_j(\varepsilon)}(b)A(\varepsilon)-B(\varepsilon),
			\notag
		\end{gather}
		corresponding to its zero eigenvalue can be chosen
		continuous at the point $\varepsilon=1$.
		
		Denote by
		\begin{gather}
			x_j(t,\varepsilon)
			=
			X_{\lambda_j(\varepsilon)}(t)f_j(\varepsilon)
			\notag
		\end{gather}
		the corresponding eigenfunctions of the boundary value problem {\color{black}\eqref{60}}, {\color{black}\eqref{61}}.
		Since all $x_j(t,\varepsilon)$ satisfy, for fixed $\varepsilon$,
		the same\footnote{\label{foot}
			This is no longer true under a suitable perturbation of the boundary condition $\eqref{52}$, provided that it does indeed depend on $\lambda$.} self-adjoint boundary condition {\color{black}\eqref{61}}, we have
		\begin{gather}
			\int_a^b
			\left(
			W_{\lambda_j(\varepsilon),\lambda_k(\varepsilon)}(t)
			x_j(t,\varepsilon),
			x_k(t,\varepsilon)
			\right)\,dt
			=0,
			\qquad
			j\ne k,
			\label{62}
		\end{gather}
		where
		\begin{gather}
			W_{\lambda,\mu}(t)
			=
			\frac{H_\lambda(t)-H_\mu(t)}
			{\lambda-\mu}
			\geq0,
			\qquad
			\lambda,\mu\in\Lambda.
			\label{63}
		\end{gather}
		
		The inequality {\color{black}\eqref{63}} follows from the well-known integral representation
		of the Nevanlinna matrix function $H_\lambda(t)$:
		\begin{gather}
			H_\lambda(t)
			=
			\alpha(t)+\lambda\beta(t)
			+
			\int_{-\infty}^{\infty}
			\left\{
			\frac1{\tau-\lambda}
			-
			\frac{\tau}{1+\tau^2}
			\right\}
			\,d\sigma_t(\tau),
			\qquad
			t\in\mathcal E,
			\label{64}
		\end{gather}
		where $\alpha(t)=\operatorname{Re}H_i(t)$,
		$\beta(t)\geq0$, and for every fixed $t\in\mathcal E$
		the matrix function $\sigma_t(\tau)$ is nondecreasing,
		\begin{gather}
			\int_{-\infty}^{\infty}
			\frac{d(\sigma_t(\tau)h,h)}
			{1+\tau^2}
			<\infty,
			\qquad
			h\in\mathfrak{H}.
			\notag
		\end{gather}
		Passing to the limit as $\varepsilon\to1$ in equality {\color{black}\eqref{62}}, we obtain
		\begin{gather}
			\int_a^b
			\left(
			W_{\lambda_0}(t)x_j(t,1),
			x_k(t,1)
			\right)\,dt
			=0,
			\qquad
			j\ne k.
			\label{65}
		\end{gather}
		
		The limiting transition is legitimate, since by virtue of {\color{black}\eqref{64}}
		there exist $\gamma_1,\gamma_2\in\Lambda$ such that
		for any $\lambda,\mu$ sufficiently close to
		$\lambda_0\in\Lambda$, 
		\begin{gather}
			0\leq
			W_{\lambda,\mu}(t)
			\leq
			W_{\gamma_1,\gamma_2}(t)
			\in L^1_{\mathrm{loc}}.
			\notag
		\end{gather}
		
		Since $d_0\le d$ in view of {\color{black}\eqref{60b}}, then
		by virtue of {\color{black}\eqref{39}}, {\color{black}\eqref{65}}, the eigenvalue $\lambda_0$ of problem
		{\color{black}\eqref{60}}, {\color{black}\eqref{61}} has exactly $d$ linearly independent eigenfunctions
		$x_j(t,1)$, $j=1,\ldots,d$.
		
		Suppose now that there are one or several groups of identically
		equal roots. Choosing in the eigenspaces corresponding to
		each of these groups an orthonormal basis continuous at the point $\varepsilon=1$,
		we complete the proof of {\color{black}Theorem \ref{theorem4}} in case 1 in the same way as in the case
		of simple roots\footnote{Note that condition {\color{black}\eqref{56}} can be replaced by the following assumption:
			at some non-real point, the matrix pair
			$(A(\lambda), B(\lambda))$ is holomorphic, nondegenerate,
			and $\mathcal Q$-neutral.
			
			Indeed, in this case, by {\color{black}\cite{10}}, the contraction $K(\lambda)$
			in the parametrization {\color{black}\eqref{49}}, {\color{black}\eqref{50}} is independent of $\lambda$
			and is a unitary matrix.
			The rest of the proof proceeds in the same way as under condition {\color{black}\eqref{56}}.}.
		
		We note, that if condition {\color{black}\eqref{56}} does not hold, then
		the justification of the passage to the limit 
		fails (see the  footnote {\color{black}\ref{foot}}).

		The proof of the theorem under condition {\color{black}\eqref{57}} or {\color{black}\eqref{58}} can be carried out
		similarly to the proof under condition {\color{black}\eqref{56}} in the case $\det A\neq 0$.
		However, following the approach of {\color{black}\cite{6}}, we present alternative proofs
		that do not rely of representation {\color{black}\eqref{59a}} type for
		$(X_\lambda(b)A(\lambda)-B(\lambda))^{-1}$
		and may be of independent interest.
		\medskip
		
		$2.$ Let
		\begin{gather}
			\det A(\lambda_0)\ne0
			\qquad
			(\text{and hence }\det A(\lambda)\not\equiv 0).
			\notag
		\end{gather}
		Then in a neighborhood of the point $\lambda_0$ the boundary condition {\color{black}\eqref{52}}
		can be written in the form
		\begin{gather}
			x(b)=C(\lambda)x(a),
			\label{66}
		\end{gather}
		where the matrix function
		$
		C(\lambda)
		=
		B(\lambda)A^{-1}(\lambda)
		$
		is meromorphic for
		$\lambda\in\mathbb C_+\cup\mathbb C_-\cup\Lambda_1$
		and, by virtue of {\color{black}\eqref{45}}, {\color{black}\eqref{47}}, satisfies the following conditions:
		
		$(i)$ at points of holomorphy for $\operatorname{Im}\lambda\ne0$
		\begin{gather}
			(\operatorname{Im}\lambda)
			\left[
			Q(a)-C^*(\lambda)Q(b)C(\lambda)
			\right]
			\geq0;
			\label{67}
		\end{gather}
		
		$(ii)$ at points of holomorphy for $\lambda\in\Lambda_1$
		\begin{gather}
			Q(a)-C^*(\lambda)Q(b)C(\lambda)=0.
			\label{68}
		\end{gather}
		Make in problem {\color{black}\eqref{51}}, {\color{black}\eqref{66}} the substitution
		\begin{gather}
			x(t)=X(t)\Gamma_a y(t),
			\notag
		\end{gather}
		where $X(t)$ is the matrix solution of the equation $l[x]=0$
		such that $X(a)=I_m$.
		
		By virtue of {\color{black}\eqref{4}}, {\color{black}\eqref{13}}, we obtain the boundary value problem
		\begin{gather}
			iJy'=\mathcal{H}_\lambda(t)y,
			\qquad
			y(b)=\Xi(\lambda)y(a),
			\label{69}
		\end{gather}
		where
		\begin{gather}
			\mathcal{H}_\lambda(t)
			=
			\Gamma_a^*X^*(t)H_\lambda(t)X(t)\Gamma_a,
			\qquad
			\Xi(\lambda)
			=
			\Gamma_a^{-1}X^{-1}(b)C(\lambda)\Gamma_a.
			\notag
		\end{gather}
		
		The matrix function $\Xi(\lambda)$ is meromorphic for
		$\lambda\in\mathbb C_+\cup\mathbb C_-\cup\Lambda_1$
		and, by virtue of {\color{black}\eqref{4}}, {\color{black}\eqref{13}}, {\color{black}\eqref{67}}, {\color{black}\eqref{68}}, satisfies the following conditions:
		
		$(i)^{\rm bis}$ at points of holomorphy for
		$\operatorname{Im}\lambda\ne0$
		\begin{gather}
			(\operatorname{Im}\lambda)
			\left[
			J-\Xi^*(\lambda)J\Xi(\lambda)
			\right]
			\geq0;
			\label{70}
		\end{gather}
		
		$(ii)^{\rm bis}$ at points of holomorphy for $\lambda\in\Lambda_1$
		\begin{gather}
			J-\Xi^*(\lambda)J\Xi(\lambda)=0.
			\label{71}
		\end{gather}
		Clearly,
		\begin{gather}
			d_0
			=
			\operatorname{def}
			\left(
			Y_{\lambda_0}(b)-\Xi(\lambda_0)
			\right),
			\notag
		\end{gather}
		$d$ is equal to the multiplicity of $\lambda_0$ as a root of the equation
		\begin{gather}
			\det\left(
			Y_\lambda(b)-\Xi(\lambda)
			\right)=0,
			\notag
		\end{gather}
		where $Y_\lambda(t)$ is a matrix solution of equation {\color{black}\eqref{69}}
		such that $Y_\lambda(a)=I_m$.
		
		Suppose that $d_0\ne d$. Then, as is known, there exist
		nonzero vectors $\xi,\eta\in\mathfrak{H}$ such that
		\begin{gather}
			\left(
			Y_{\lambda_0}(b)-\Xi(\lambda_0)
			\right)\xi=0,
			\notag\\
			\left(
			Y_{\lambda_0}(b)-\Xi(\lambda_0)
			\right)\eta
			+
			\left(
			\dot Y_{\lambda_0}(b)-\dot\Xi(\lambda_0)
			\right)\xi
			=0.
			\notag
		\end{gather}
		
		From this, analogously to {\color{black}\cite{6}} 
		(where $\mathcal H_\lambda(t)=\lambda H(t)$, $\Xi(\lambda)$ is independent of $\lambda$), we derive the equality
		\begin{gather}
			i\,
			\xi^*
			\Xi^*(\lambda_0)
			J\dot\Xi(\lambda_0)\xi
			=\xi^*
			\int_a^b
			Y_{\lambda_0}^*(t)
			\dot{\mathcal H}_{\lambda_0}(t)
			Y_{\lambda_0}(t) 
			\,dt\,\xi.
			\label{72}
		\end{gather}
		
		To complete the proof we shall need the following lemma,
		which may also be of independent interest.
		
		\begin{lemma}\label{lemma7} 
			Let the matrix function $\Xi(\lambda)$, meromorphic for
			$\lambda\in\mathbb C_+\cup\mathbb C_-\cup\Omega$, where $\Omega$
			is some interval of the real axis, satisfy conditions $(i)^{\rm bis}$,
			$(ii)^{\rm bis}$ with $\Lambda_1$ replaced by $\Omega$.
			Suppose $\Xi(\lambda)$ is holomorphic at the point $\mu_0\in\Omega$.
			Then
			\begin{gather}
				i\Xi^*(\mu_0)J\dot\Xi(\mu_0)\leq0.
				\label{73}
			\end{gather}
		\end{lemma}
		
		\begin{proof}
			Suppose first that there exists $\mu\in\mathbb C_+$ such that
			$1\notin\sigma(\Xi(\mu))$, and hence
			$
			\det(\Xi(\mu)-I_m)\ne0.
			$
			
			Consider the matrix function
			\begin{gather}
				\begin{aligned}
					\mathcal N(\lambda)
					&=
					-\frac12
					(\Xi(\lambda)+I_m)
					(\Xi(\lambda)-I_m)^{-1}
					(iJ)^{-1}
					\\
					&=
					-\frac12(iJ)^{-1}
					-
					(iJ (\Xi(\lambda)-I_m))^{-1}.
				\end{aligned}
				\label{74}
			\end{gather}
			
			By virtue of {\color{black}\eqref{71}},
			$
			\mathcal N(\lambda)=\mathcal N^*(\bar\lambda).
			$
			Since
			\begin{gather}
				\frac{2\operatorname{Im}\mathcal N(\lambda)}
				{\operatorname{Im}\lambda}
				=
				(J(\Xi(\lambda)-I_m))^{*-1}
				\left[
				\frac{
					\Xi^*(\lambda)J\Xi(\lambda)-J
				}{
					\operatorname{Im}\lambda
				}
				\right]
				(J(\Xi(\lambda)-I_m))^{-1},
				\qquad
				\operatorname{Im}\lambda\ne0,
				\notag
			\end{gather}
			we have
			$
			\frac{\operatorname{Im}\mathcal N(\lambda)}
			{\operatorname{Im}\lambda}
			\leq0,
			\ 
			\operatorname{Im}\lambda\ne0,
			$ by virtue of {\color{black}\eqref{70}}.
			
			Consequently, the matrix function $-\mathcal N(\lambda)$ is a
			Nevanlinna function.
			
			Therefore, if $\mu_0\in\Omega$ is not its pole,
			then the integral representation of a Nevanlinna matrix
			function implies that
			$
			\dot N(\mu_0)\leq0.
			$
			
			Let us compute $\dot{\mathcal N}(\mu_0)$. Denote
			$\Xi(\mu_0)=\Xi$, $\dot\Xi(\mu_0)=\dot\Xi$.
			Using the second equality in {\color{black}\eqref{74}}, we have
			\begin{align*}
				\dot{\mathcal N}(\mu_0)&=(iJ(\Xi-I_m))^{-1}iJ\dot\Xi 
				(iJ(\Xi-I_m))^{-1}=\\
				&=(iJ(\Xi-I_m))^{* -1}(iJ(\Xi-I_m))^{*}
				(iJ(\Xi-I_m))^{-1}iJ\dot\Xi (iJ(\Xi-I_m))^{-1}.
			\end{align*}
			But, since in view of condition $(ii)^{\rm bis}$
			for $\Xi(\lambda)$ at $\lambda\in\Omega$, one has
			\begin{align*}
				(J(\Xi-I_m))^*=\Xi^* J (I_m-\Xi),
			\end{align*}
			then
			\begin{gather}
				\begin{aligned}
					\dot{\mathcal N}(\mu_0)
					&=
					(J(\Xi-I_m))^{*-1}
					\,i\Xi^*J\dot\Xi\,
					(J(\Xi-I_m))^{-1}.
				\end{aligned}
				\label{75}
			\end{gather}
			Consequently, {\color{black}\eqref{73}} follows from $\dot{\mathcal N}(\mu_0)\leq0$.
			
			By virtue of {\color{black}\eqref{75}}, inequality {\color{black}\eqref{73}} is proved when $\mu_0$ is not
			a pole of $N(\lambda)$ {\color{black}\eqref{74}}.
			
			But since the matrix function
			$\Xi^*(\bar\lambda)J\dot \Xi(\lambda)$ is analytic at the point $\mu_0$,
			by a limiting transition we obtain that inequality
			{\color{black}\eqref{73}} is also valid when $\mu_0$ is a pole of
			$N(\lambda)$.
			
			Finally, let $1\in\sigma(\Xi(\lambda))$. Then replace
			$\Xi(\lambda)$ in $\mathcal N(\lambda)$ by
			$e^{i\theta}\Xi(\lambda)$, where $\theta\in[0,2\pi)$ is chosen so
			that $\exists \mu\in\mathbb C_+$:
			$
			1\notin\sigma\left(
			e^{i\theta}\Xi(\mu)
			\right).
			$
			
			This proves the lemma in the general case.
		\end{proof}
		
		Comparing {\color{black}\eqref{39}}, {\color{black}\eqref{72}}, and {\color{black}Lemma \ref{lemma7}}, we see that when
		condition {\color{black}\eqref{57}} is satisfied, the inequality $d_0\ne d$ is impossible.
		
		\medskip
		
		$3.$ Let
		\begin{gather}
			\det\left(
			X_{\lambda_0}(b)A(\lambda_0)+B(\lambda_0)
			\right)\ne0.
			\notag
		\end{gather}
		Consider the Nevanlinna matrix function
		\begin{gather}
			\mathcal M(\lambda)=-M^{-1}(\lambda),
			\notag
		\end{gather}
		where $M(\lambda)$ is given by {\color{black}\eqref{54}}.
		
		It is clear that $d_0=\operatorname{def}\mathcal M(\lambda_0)$,
		and $d$ is equal to the multiplicity of $\lambda_0$ as a root of the equation $
		\det\mathcal M(\lambda)=0.
		$
		
		Suppose that $d_0\ne d$. Then there exist nonzero vectors
		$\xi,\eta\in\mathfrak{H}$ such that
		\begin{gather}
			\mathcal M(\lambda_0)\xi=0,
			\qquad
			\mathcal M(\lambda_0)\eta
			+
			\dot{\mathcal M}(\lambda_0)\xi
			=0.
			\label{76}
		\end{gather}
		Since $
		\mathcal M(\lambda_0)=\mathcal M^*(\lambda_0),
		$
		we have $
		\xi^*\mathcal M(\lambda_0)=0.
		$
		Therefore $
		\xi^*\dot{\mathcal M}(\lambda_0)\xi=0
		$ by virtue of {\color{black}\eqref{76}}.
		
		But then, from the integral representation
		\begin{gather}
			\mathcal M(\lambda)
			=
			\alpha+\beta\lambda
			+
			\int_{-\infty}^{\infty}
			\left\{
			\frac1{\tau-\lambda}
			-
			\frac{\tau}{1+\tau^2}
			\right\}
			d\sigma(\tau),
			\notag
		\end{gather}
		where $\alpha=\alpha^*$, $\beta\geq0$, and the matrix function
		$\sigma(\tau)$ is nondecreasing,
		$
		\int_{-\infty}^{\infty}
		\frac{d\sigma(\tau)}
		{1+\tau^2}
		<\infty,
		$
		it follows that
		\begin{gather}
			0
			=
			\xi^*\dot{\mathcal M}(\lambda_0)\xi
			=
			\xi^*\beta\xi
			+
			\int_{-\infty}^{\infty}
			\frac{
				d(\xi^*\sigma(\tau)\xi)
			}{
				(\tau-\lambda_0)^2
			}.
			\label{77}
		\end{gather}
		
		It follows from {\color{black}\eqref{76}}, {\color{black}\eqref{77}}, and the fact that $\mathcal M(\lambda_0)\xi=0$
		that $
		\mathcal M(\lambda)\xi=0
		$
		at points of analyticity, and therefore all $\lambda\in\Lambda_1$
		from a neighborhood of the point $\lambda_0$ would be eigenvalues
		of problem {\color{black}\eqref{51}}, {\color{black}\eqref{52}}, which is impossible.
		
		Thus, when condition {\color{black}\eqref{58}} is satisfied, the inequality
		$d_0\ne d$ is impossible.
		
		\medskip
		
		$4.$ Let the boundary condition {\color{black}\eqref{52}} be separated at the points of holomorphy
		of the matrix pair $(A(\lambda),B(\lambda))$.
		Then $m=2k$.
		
		Choose the matrices $\Gamma_a$, $\Gamma_b$ in {\color{black}\eqref{4}} so that
		{\color{black}\eqref{19}} holds. Then, by {\color{black}Lemmas \ref{lemma1}, \ref{lemma4}}, the matrix function $K(\lambda)$
		in representation {\color{black}\eqref{49}}, {\color{black}\eqref{50}} of the matrix pair
		$(A(\lambda),B(\lambda))$ has the form
		\begin{gather}
			K(\lambda)
			=
			\begin{pmatrix}
				0 & k_2(\lambda)\\
				k_3(\lambda) & 0
			\end{pmatrix},
			\notag
		\end{gather}
		with $k\times k$ blocks $k_2(\lambda)$, $k_3(\lambda)$.
		
		Use the representation from {\color{black}\eqref{49}}, {\color{black}\eqref{50}} corresponding to
		$\lambda\in\mathbb C_+\cup\Lambda_1$; we obtain
		\begin{gather}
			A(\lambda)
			=
			\Gamma_a
			\begin{pmatrix}
				I_k & 0\\
				k_3(\lambda) & 0
			\end{pmatrix}
			S(\lambda),
			\qquad
			B(\lambda)
			=
			\Gamma_b
			\begin{pmatrix}
				0 & k_2(\lambda)\\
				0 & -I_k
			\end{pmatrix}
			S(\lambda).
			\label{78}
		\end{gather}
		
		Denote
		\begin{gather}
			\Gamma_b^{-1}X_\lambda(b)\Gamma_a
			=
			\begin{pmatrix}
				x_1(\lambda) & x_2(\lambda)\\
				x_3(\lambda) & x_4(\lambda)
			\end{pmatrix},
			\notag
		\end{gather}
		where all blocks are square,
		\begin{gather}
			x_1(\lambda)+x_2(\lambda)k_3(\lambda)=a(\lambda),
			\qquad
			x_3(\lambda)+x_4(\lambda)k_3(\lambda)=b(\lambda).
			\notag
		\end{gather}
		
		Then it follows from {\color{black}\eqref{78}} that
		\begin{multline} 
			X_\lambda(b)A(\lambda)-B(\lambda)
			=
			\Gamma_b
			\begin{pmatrix}
				a(\lambda) & -k_2(\lambda)\\
				b(\lambda) & I_k
			\end{pmatrix}
			S(\lambda)
			\\
			=
			\Gamma_b
			\begin{pmatrix}
				-k_2(\lambda) & I_k\\
				I_k & 0
			\end{pmatrix}
			\begin{pmatrix}
				I_k & 0\\
				0 & a(\lambda)+k_2(\lambda)b(\lambda)
			\end{pmatrix}
			\begin{pmatrix}
				b(\lambda) & I_k\\
				I_k & 0
			\end{pmatrix}
			S(\lambda).
			\label{79}
		\end{multline}
		It follows from {\color{black}\eqref{79}} that
		$d_0
		=
		\operatorname{def}
		\left(
		a(\lambda_0)+k_2(\lambda_0)b(\lambda_0)
		\right),$
		and $d$ is equal to the multiplicity of $\lambda_0$ as a root of the equation $
		\det\left(
		a(\lambda)+k_2(\lambda)b(\lambda)
		\right)=0.
		$
		By virtue of {\color{black}\eqref{78}}, {\color{black}\eqref{79}},
		\begin{multline}
			A(\lambda)
			\left(
			X_\lambda(b)A(\lambda)-B(\lambda)
			\right)^{-1}
			\\
			\qquad=
			\Gamma_a
			\begin{pmatrix}
				0 &
				\left(
				a(\lambda)+k_2(\lambda)b(\lambda)
				\right)^{-1}
				\\
				0 &
				k_3(\lambda)
				\left(
				a(\lambda)+k_2(\lambda)b(\lambda)
				\right)^{-1}
			\end{pmatrix}
			\begin{pmatrix}
				0 & I_k\\
				I_k & k_2(\lambda)
			\end{pmatrix}
			\Gamma_b^{-1}.
			\label{80}
		\end{multline}
		
		Analogously to the proof of the theorem under condition 1, represent
		\begin{gather}
			\left(
			a(\lambda)+k_2(\lambda)b(\lambda)
			\right)^{-1}
			\notag
		\end{gather}
		in a form of type {\color{black}\eqref{59}}. Then, in view of {\color{black}\eqref{60}}-type connection 
		(with $A(\lambda),B(\lambda)$ instead of $A,B$) between
		$
		A(\lambda)
		\left(
		X_\lambda(b)A(\lambda)-B(\lambda)
		\right)^{-1}
		$
		and the Nevanlinna matrix function $M(\lambda)$ {\color{black}\eqref{54}},
		we obtain $d_0=d_1$ if condition 4 is satisfied.
		
		The theorem is proved.\footnote{Note that the separation of the boundary condition {\color{black}\eqref{52}}
			at all points where the matrix pair $(A(\lambda), B(\lambda))$
			is holomorphic is equivalent to its separation in a
			neighborhood of some point $\mu \in \mathbb{C}_+ \cup \Lambda_1$
			at which this pair is holomorphic and nondegenerate.
			This follows from the holomorphy of $K(\lambda)$ and {\color{black}Lemma~\ref{lemma4}}.}
	\end{proof}
	
	The following example shows that when
	$\lambda_0\in\Lambda_1$ is an eigenvalue of the boundary value
	problem {\color{black}\eqref{51}}, {\color{black}\eqref{52}}, condition 3 in {\color{black}Theorem \ref{theorem4}} may hold,
	while the remaining conditions do not.
	
	\begin{example}\label{example6}
		Consider the boundary value problem {\color{black}\eqref{51}}, {\color{black}\eqref{52}}, in which system {\color{black}\eqref{51}}
		has the form
		\begin{gather}
			\begin{pmatrix}
				0 & 0 & -1\\
				0 & -i & 0\\
				1 & 0 & 0
			\end{pmatrix}
			x'=\lambda x,
			\qquad
			0\leq t\leq \frac{\pi}{2},
			\label{81}
		\end{gather}
		and the matrix functions $A(\lambda)$, $B(\lambda)$ in boundary condition
		{\color{black}\eqref{52}} are equal to
		\begin{gather}
			A(\lambda)=A=
			\begin{pmatrix}
				1 & 0 & 1\\
				0 & 1 & 0\\
				2 & 0 & 2
			\end{pmatrix},
			\qquad
			B(\lambda)=
			\begin{pmatrix}
				0 & 0 & 1\\
				0 & v(\lambda) & 0\\
				0 & 0 & 1
			\end{pmatrix},
			\label{82}
		\end{gather}
		where the function $v(\lambda)$ is analytic for
		$\lambda\in\mathbb C_+\cup\mathbb R^1$,
		$|v(\lambda)|<1$ $(\lambda\in\mathbb C_+)$,
		$|v(\lambda)|=1$ $(\lambda\in\mathbb R^1)$,
		$v(1)=i$, $v(\lambda)=1/\bar v(\bar \lambda)$ ($\lambda\in \mathbb C_-$).
		
		For $H_\lambda(t)=\lambda I_3$, conditions 1, 2 are obviously satisfied.
		
		Since
		\begin{align*}
			& A^*A+B^*(\lambda)B(\lambda)
			=
			\begin{pmatrix}
				5 & 0 & 5\\
				0 & 1+|v(\lambda)|^2 & 0\\
				5 & 0 & 7
			\end{pmatrix}
			>0,\quad\lambda\in \mathbb C_+\cup \mathbb R^1
			\\
			&	B^*(\lambda)Q(b)B(\lambda)-A^*Q(a)A
			=
			\begin{pmatrix}
				0 & 0 & 0\\
				0 & |v(\lambda)|^2-1 & 0\\
				0 & 0 & 0
			\end{pmatrix}
			\leq0,
			\quad
			\lambda\in\mathbb C_+,
			\\
			&	B^*(\lambda)Q(b)B(\lambda)-A^*Q(a)A=0,
			\quad
			\lambda\in\mathbb R^1,
		\end{align*}
		hence conditions {\color{black}\eqref{44}}--{\color{black}\eqref{47}} are satisfied.
		
		For equation {\color{black}\eqref{81}}
		\begin{gather*}
			X_\lambda(t)
			=
			\exp\left\{
			\begin{pmatrix}
				0 & 0 & 1\\
				0 & i & 0\\
				-1 & 0 & 0
			\end{pmatrix}
			\lambda t
			\right\}
			\quad\Longrightarrow\quad
			X_1\left(\frac{\pi}{2}\right)
			=
			\begin{pmatrix}
				0 & 0 & 1\\
				0 & i & 0\\
				-1 & 0 & 0
			\end{pmatrix}.
		\end{gather*}
		Therefore
		\begin{gather*}
			\det\left(
			X_1\left(\frac{\pi}{2}\right)A-B(1)
			\right)
			=
			\begin{vmatrix}
				2 & 0 & 1\\
				0 & 0 & 0\\
				-1 & 0 & -2
			\end{vmatrix}
			=0.
		\end{gather*}
		
		Thus $\lambda=\lambda_0=1$ is an eigenvalue
		of the boundary value problem {\color{black}\eqref{51}}, {\color{black}\eqref{52}}, {\color{black}\eqref{81}}, {\color{black}\eqref{82}}.
		
		On the one hand, since
		\begin{gather*}
			\det\left(
			X_1\left(\frac{\pi}{2}\right)A+B(1)
			\right)
			=
			\begin{vmatrix}
				2 & 0 & 3\\
				0 & 2i & 0\\
				-1 & 0 & 0
			\end{vmatrix}
			\ne0,
		\end{gather*}
		condition 3 of {\color{black}Theorem \ref{theorem4}} is satisfied for $\lambda=\lambda_0=1$.
		
		On the other hand, we have:
		\begin{itemize}
			\item 
			Since $B(\lambda)$ depends on $\lambda$, condition 1 of {\color{black}Theorem \ref{theorem4}}
			is not satisfied.
			
			\item Since $\det A=0$, condition 2 of {\color{black}Theorem \ref{theorem4}} is not satisfied.
			
			\item Since
			\begin{gather*}
				A^*QA=
				\begin{pmatrix}
					0 & 0 & 0\\
					0 & 1 & 0\\
					0 & 0 & 0
				\end{pmatrix}
				\ne0,
			\end{gather*}
			condition 4 of {\color{black}Theorem \ref{theorem4}} is not satisfied.
		\end{itemize}
	\end{example}
	
	We give an example of a class of matrix pairs defining boundary conditions
	analogous to generalized periodic ones.
	
	\begin{example}\label{example7}
		Denote by $Y_\lambda(t)$ the matrix solution of the system
		\begin{gather}
			-l[y]=\mathcal{H}_\lambda(t)y,
			\qquad
			a\leq t\leq b,
			\label{83}
		\end{gather}
		such that $Y_\lambda(a)=I_m$.
		The matrix function $\mathcal H_\lambda(t)$ in system {\color{black}\eqref{83}} satisfies the same condition 1
		as $H_\lambda(t)$ (possibly with the set
		$\mathcal E$ replaced by another set of full measure and the interval $\Lambda$
		by another interval $\Lambda_1\subseteq\Lambda$).
		
		Then the matrix pair
		\begin{gather*}
			A(\lambda)=I_m,
			\qquad
			B(\lambda)=Y_\lambda(b)
		\end{gather*}
		satisfies conditions 1--3.
		
		For example, if in the system \eqref{1}
		\begin{gather*}
			i Q(t)=
			\begin{pmatrix}
				0 & -I_k\\
				I_k & 0
			\end{pmatrix},
		\end{gather*}
		then, taking
		\begin{gather*}
			\mathcal{H}_\lambda(t)
			=
			\begin{pmatrix}
				0 & 0\\
				0 & 	m(\lambda)
			\end{pmatrix},
		\end{gather*}
		where the $k\times k$ Nevanlinna matrix function $m(\lambda)$
		is analytic on the interval $\Lambda_1\subseteq\Lambda$, we obtain
		with the help of the system \eqref{83} on $(a,b)=(0,1)$
		the matrix pair
		\begin{gather*}
			A(\lambda)=I_m,
			\qquad
			B(\lambda)=
			\begin{pmatrix}
				I_k  & -m(\lambda)\\
				0 & I_k
			\end{pmatrix},
		\end{gather*}
		satisfying conditions 1--3.
		
		We note that in the parametrization {\color{black}\eqref{49}}, {\color{black}\eqref{50}}, for
		$\lambda\in\mathbb C_+\cup\Lambda_1$, this pair has
		\begin{gather*}
			\Gamma_a=\Gamma_b=
			\frac{1}{\sqrt{2}}
			\begin{pmatrix}
				iI_k & -iI_k\\
				I_k & I_k
			\end{pmatrix},
			\\
			K(\lambda)=
			\begin{pmatrix}
				2i\bigl(m(\lambda)+2i I_k\bigr)^{-1}
				&
				m(\lambda)\bigl(m(\lambda)+2i I_k\bigr)^{-1}
				\\
				-m(\lambda)\bigl(m(\lambda)+2i I_k\bigr)^{-1}
				&
				-2i\bigl(m(\lambda)+2i I_k\bigr)^{-1}
			\end{pmatrix},
			\\
			S(\lambda)=
			\frac{1}{\sqrt{2}}
			\begin{pmatrix}
				-iI_k & I_k\\
				-iI_k & im(\lambda)-I_k
			\end{pmatrix}.
		\end{gather*}
	\end{example}

	\section{Multiplicity of eigenvalues in two-dimensional case}
	\label{section4}
	
	\begin{remark}\label{remark2}\itshape In the general case, for the multiplicity $d_0$ of an eigenvalue
		$\lambda_0\in\Lambda_1$ of the boundary value problem {\color{black}\eqref{51}}--{\color{black}\eqref{52}}, one has $d_0\leq m$.
		If, however, in this problem the boundary condition {\color{black}\eqref{52}} is separated at
		$\lambda=\lambda_0$, then $d_0\leq k=\frac{m}{2}$ by {\color{black}Remark \ref{remark1}}
		and {\color{black}Corollary \ref{corollary1}}.
	\end{remark}
	
	Throughout the remainder of this section, $\dim\mathfrak{H}=2$.
	
	The following lemma shows that in the two-dimensional case the boundary condition
	{\color{black}\eqref{52}} is either equivalent to a coupled one or is separated.
	(For self-adjoint boundary value problem for scalar Sturm-Liouville 
	equation such statement is known, see {\color{black}\cite[Lemma~4.21]{23}}.)
	
	\begin{lemma}\label{lemma8} 
		Let the matrix pair $(A(\lambda),B(\lambda))$ satisfy
		conditions 1--3. Suppose that at $\lambda=\mu$ this pair is
		nondegenerate and holomorphic. Then either 
		\begin{itemize}
			\item boundary condition \eqref{52} is coupled, i.e.
			one of the determinants
			$\det A(\mu)$ or $\det B(\mu)$ is nonzero   {\rm ($\det A(\mu)\ne0\Longleftrightarrow\det B(\mu)\ne0$, if
				$\operatorname{Im}\mu=0$)} and the boundary condition
			{\color{black}\eqref{52}}  at $\lambda=\mu$ is equivalent to a boundary condition of the form
			\begin{gather}
				x(b)=C(\mu)x(a)
				\qquad\text{or}\qquad
				x(a)=C(\mu)x(b),
				\label{84}
			\end{gather}
			where
			$C(\mu)=B(\mu)A^{-1}(\mu)$ or
			$C(\mu)=A(\mu)B^{-1}(\mu)$, respectively, or 
			
			\item at $\lambda=\mu$ the boundary condition
			{\color{black}\eqref{52}} is separated.
		\end{itemize}
	\end{lemma}
	
	\begin{proof}
		Suppose for definiteness that that $\mu\in \mathbb{C}_+\cup\Lambda_1$.
		
		Let the matrix function $Q(t)$ be definite.
		Then at $\lambda=\mu$ boundary condition {\color{black}\eqref{52}} is equivalent to one
		or both conditions {\color{black}\eqref{84}}, by virtue of {\color{black}\eqref{49}}, {\color{black}\eqref{50}}.
		
		Let the matrix function $Q(t)$ be indefinite.
		Choose matrices $\Gamma_a$, $\Gamma_b$ in {\color{black}\eqref{4}} such that
		{\color{black}\eqref{19}} holds and suppose the contraction $K(\lambda)$ in {\color{black}\eqref{49}}, {\color{black}\eqref{50}} at $\lambda=\mu$ is
		\begin{gather}
			K(\mu)=
			\begin{pmatrix}
				k_1 & k_2\\
				k_3 & k_4
			\end{pmatrix}.
			\notag
		\end{gather}
		Then
		\begin{gather}
			\det A(\mu)=k_4\det(\Gamma_aS(\mu)),
			\qquad
			\det B(\mu)=-k_1\det(\Gamma_bS(\mu)).
			\notag
		\end{gather}
		Therefore, if $|k_1|+|k_4|\ne0$, then at least one of
		the determinants $\det A(\mu)$, $\det B(\mu)$ is nonzero, and hence
		at $\lambda=\mu$ boundary condition {\color{black}\eqref{52}} is equivalent to one or
		both conditions {\color{black}\eqref{84}}.
		
		If $|k_1|+|k_4|=0$, then at $\lambda=\mu$ boundary condition
		{\color{black}\eqref{52}} is separated by {\color{black}Lemma \ref{lemma4}}.
		
		The lemma is proved.
	\end{proof}
	
	The following assertion follows from {\color{black}Theorem \ref{theorem4}} and {\color{black}Remark \ref{remark2}}.
	
	\begin{theorem}\label{theorem5}  
		Let $\lambda_0\in\Lambda_1$ be an eigenvalue
		of the boundary value problem {\color{black}\eqref{51}}, {\color{black}\eqref{52}}. Then:
		
		$1.$ If at $\lambda=\lambda_0$ boundary condition {\color{black}\eqref{52}} is separated,
		then the multiplicity of $\lambda_0$ is equal to 1. This assertion is equivalent to
		$D(\lambda_0)=0$, $\dot D(\lambda_0)\ne0$, if
		condition 4 of {\color{black}Theorem \ref{theorem4}} is satisfied.
		
		$2.$ If at $\lambda=\lambda_0$, the boundary condition {\color{black}\eqref{52}} is coupled, then the multiplicity of $\lambda_0$ may
		be equal to 1 or 2.\footnote{
			Multiplicity 2 is obviously equivalent to
			$X_{\lambda_0}(b)=B(\lambda_0)A^{-1}(\lambda_0)$.
		}
		In this case:
		\begin{itemize}
			\item the multiplicity of $\lambda_0$ is $1$ if and only if
			\begin{gather}
				D(\lambda_0)=0,
				\qquad
				\dot D(\lambda_0)\ne0;
				\notag
			\end{gather}
			
			\item the multiplicity of $\lambda_0$ is $2$ if and only if
			\begin{gather}
				D(\lambda_0)=0,
				\qquad
				\dot D(\lambda_0)=0,\qquad
				\ddot D(\lambda_0)=0
				\notag
			\end{gather}
		\end{itemize}
	\end{theorem}
	
	We refine this result for the case when system {\color{black}\eqref{51}} is
	real (for $\lambda\in\Lambda_1$), and boundary condition {\color{black}\eqref{52}}
	is equivalent to a coupled condition which does not depend on $\lambda$.
	
	Let system {\color{black}\eqref{51}} be real for $\lambda\in\Lambda_1$.
	Then there exists such function $q(t)$ such that 
	\begin{gather}
		iQ(t)=|q(t)|j,
		\qquad
		j=
		\begin{pmatrix}
			0 & -1\\
			1 & 0
		\end{pmatrix}
		\quad\text{if }q(t)>0,
		\qquad
		j=
		\begin{pmatrix}
			0 & 1\\
			-1 & 0
		\end{pmatrix}
		\quad\text{if }q(t)<0,
		\notag
	\end{gather}
	and
	$
	H_{\bar\lambda}^*(t)=H_\lambda(t)=H_\lambda^T(t),
	\ 
	\lambda\in
	\mathbb C_+\cup\mathbb C_-\cup\Lambda_1.
	$
	
	Suppose that in representation {\color{black}\eqref{49}}, {\color{black}\eqref{50}} of the matrix pair
	$(A(\lambda),B(\lambda))$ from boundary condition {\color{black}\eqref{52}}, the contraction
	$K(\lambda)$ does not depend on $\lambda$:
	$
	K(\lambda)=K.
	$
	
	Then $K^*=K^{-1}$ by virtue of {\color{black}\eqref{47}} and {\color{black}Lemma \ref{lemma1}}.
	Suppose also that $\det A(\lambda)\ne0$ at some point of holomorphy.
	Then $\det A(\lambda)\ne0$ for $\lambda\in\Lambda_1$ by virtue of
	{\color{black}\eqref{46}}, {\color{black}\eqref{47}}, {\color{black}\eqref{49}}, and for $\lambda\in\Lambda_1$ boundary condition
	{\color{black}\eqref{52}} is equivalent to the condition
	
	\begin{gather}
		x(b)=C_1x(a),
		\label{85}
	\end{gather}
	where $C_1=B(\lambda)A^{-1}(\lambda)$ does not depend on $\lambda$ and
	\begin{gather}
		C_1^*Q(b)C_1=Q(a).
		\notag
	\end{gather}
	
	It is easy to see that the matrix
	\begin{gather}
		C=\sqrt{\frac{q(b)}{q(a)}}\,C_1
		\notag
	\end{gather}
	is $j$-unitary. Therefore, as is known, it can be represented
	in the form
	\begin{gather}
		C=e^{i\varphi}R_1,
		\qquad
		0\le \varphi\leq\pi,
		\label{85a}
	\end{gather}
	where the matrix $R_1$ is real, $\mathrm{det}R_1=1$
	\footnote{Indeed, it follows from the $j$-unitarity of the matrix $C$ 
		that $C=e^{i\psi}\bar C$, where $e^{i\psi}=\det C$. 
		Hence, we deduce the equality {\color{black}\eqref{85a}} with $\varphi=\psi/2$,
		$0\le \varphi<\pi$ and real $R_1=e^{-i\varphi}C$. 
		Conversely, every matrix of {\color{black}\eqref{85a}} type is $j$-unitary.
		
		We note that representation {\color{black}\eqref{85a}} with $\varphi=\pi$ is equivalent to 
		the one with $\varphi=0$ and $-R_1$ instead of $R_1$.
		But, in view of the subsequent application of Floquet theory,
		it is convenient to fix $R$ and vary $\varphi \in [0,\pi]$
		in the boundary condition {\color{black}\eqref{86}}, {\color{black}\eqref{85a}}, as in {\color{black}\cite[Remark 2.6]{4}}.
	}.
	Thus boundary condition {\color{black}\eqref{85}} can be written as
	\begin{gather}
		x(b)=e^{i\varphi}Rx(a),
		\qquad
		0\le\varphi\leq\pi,
		\label{86}
	\end{gather}
	where
	\begin{gather}
		R=\sqrt{\frac{q(a)}{q(b)}}\,R_1.
		\notag
	\end{gather}
	
	For problem {\color{black}\eqref{51}}, {\color{black}\eqref{52}}, {\color{black}\eqref{86}}, define an analogue of the Floquet discriminant
	(Hill discriminant)
	\begin{gather}
		\Delta(\lambda)=\frac12\operatorname{sp}
		\left(R^{-1}X_\lambda(b)\right).
		\notag
	\end{gather}
	
	The following theorem concerns the eigenvalues $\lambda\in\Lambda_1$ of problem
	{\color{black}\eqref{51}}, {\color{black}\eqref{52}}, {\color{black}\eqref{86}} and their multiplicities.
	
	\begin{theorem}\label{theorem6}\leavevmode 
		
		\begin{itemize}
			\item[1.] $\lambda\in\Lambda_1$ is an eigenvalue if and only if
			$\Delta(\lambda)=\cos\varphi.$
			
			\item[2.] For $\varphi\ne0,\pi$, eigenvalues can only be simple.
			
			\item[3.] The following assertions a)--c) are equivalent.
			
			\begin{itemize}
				\item[a)] For $\varphi=0$ ($\varphi=\pi$), the eigenvalue $\lambda$
				is simple.
				
				\item[b)] The matrix $R^{-1}X_\lambda(b)$ is similar to the Jordan block
				\begin{gather}
					\begin{pmatrix}
						1 & 1\\
						0 & 1
					\end{pmatrix}
					\qquad
					\left(
					\begin{pmatrix}
						-1 & 1\\
						0 & -1
					\end{pmatrix}
					\right).
					\notag
				\end{gather}
				
				\item[c)] $
				\Delta(\lambda)=1
				\qquad
				(\Delta(\lambda)=-1),
				\qquad
				\dot\Delta(\lambda)\ne0;
				$\\ 
				and in this case
				$
				\dot\Delta(\lambda)>0
				\qquad
				(\dot\Delta(\lambda)<0).
				$
			\end{itemize}
			
			\item[4.] The following assertions a)--c) are equivalent.
			\begin{itemize}
				
				\item[a)] For $\varphi=0$ ($\varphi=\pi$), the eigenvalue $\lambda$
				has multiplicity two.
				
				\item[b)] $
				X_\lambda(b)=R
				\qquad
				(X_\lambda(b)=-R).
				$
				
				\item[c)] $\Delta(\lambda)=1$, 
				$(\Delta(\lambda)=-1)$, 
				$\dot\Delta(\lambda)=0;$\\
				and in this case
				$\ddot\Delta(\lambda)<0$
				$(\ddot\Delta(\lambda)>0)$.
			\end{itemize}
		\end{itemize}
	\end{theorem}
	
	\begin{proof}
		The substitution
		\begin{gather}
			x(t)=\frac{1}{\sqrt{|q(t)|}}\,U(t)y(t),
			\notag
		\end{gather}
		where
		$
		U(t)=e^{\Gamma\frac{t-a}{b-a}},
		\qquad
		\Gamma=\ln R_1,
		$
		and $\ln R_1$ is chosen so that $(j\Gamma)^*=j\Gamma$
		(see {\color{black}\cite{3}}, {\color{black}\cite{22}}), reduces the boundary value problem {\color{black}\eqref{51}}, {\color{black}\eqref{52}}, {\color{black}\eqref{86}}
		to the following boundary value problem
		\begin{gather}
			jy'=
			\left[
			-U^*(t)j\Gamma U(t)
			+
			\frac{1}{|q(t)|}
			U^*(t)H_\lambda(t)U(t)
			\right]y,
			\qquad
			a\leq t\leq b,
			\label{87}
			\\
			y(b)=e^{i\varphi}y(a).
			\label{88}
		\end{gather}
		
		The eigenvalues and their multiplicities for problems {\color{black}\eqref{51}}, {\color{black}\eqref{52}}, {\color{black}\eqref{86}}
		and {\color{black}\eqref{87}}, {\color{black}\eqref{88}} coincide.
		
		Denote by $Y_\lambda(t)$ the matrix solution of equation {\color{black}\eqref{87}} such
		that $Y_\lambda(a)=I_2$. It is clear that
		\begin{gather}
			Y_\lambda(t)
			=
			\sqrt{\frac{q(t)}{q(a)}}\,
			U^{-1}(t)X_\lambda(t).
			\notag
		\end{gather}
		
		In what follows, equation {\color{black}\eqref{87}} is regarded as an equation with periodic
		coefficients of period $T=b-a$. Then its monodromy matrix is
		
		\begin{gather}
			Y_\lambda(b)=R^{-1}X_\lambda(b),
			\notag
		\end{gather}
		and its eigenvalues $\rho_1(\lambda)$, $\rho_2(\lambda)$ are
		the multipliers of equation {\color{black}\eqref{87}}.
		
		Transform equation {\color{black}\eqref{53}} corresponding to the boundary value problem
		{\color{black}\eqref{51}}, {\color{black}\eqref{52}}, {\color{black}\eqref{86}}. For $\lambda\in\Lambda_1$ we have:
		\begin{align}\notag
			D(\lambda)
			&=
			\det\left(X_\lambda(b)A(\lambda)-B(\lambda)\right)
			=
			\det A(\lambda)
			\det\left(X_\lambda(b)-C_1\right)
			\\\notag
			&=
			\det(A(\lambda)R)
			\det\left(Y_\lambda(b)-e^{i\varphi}I_2\right)
			\\\notag
			&=
			\det(A(\lambda)R)
			\left(
			e^{2i\varphi}
			-e^{i\varphi}\operatorname{sp}Y_\lambda(b)+1
			\right)
			\\
			&=
			2e^{i\varphi}\det(A(\lambda)R)
			\left(\cos\varphi-\Delta(\lambda)\right)
			=0.
			\label{89}
		\end{align}
		
		In proving {\color{black}\eqref{89}}, we used the equality
		$
		\det Y_\lambda(b)=1,
		\notag
		$
		which follows from the fact that the matrix $Y_\lambda(b)$
		is real for $\lambda\in\Lambda_1$
		(although the matrix $U(t)$ in {\color{black}\eqref{87}} need not be real), and from the fact that
		\begin{gather}
			Y_\lambda^*(b)jY_\lambda(b)=j,\ \lambda\in \Lambda_1.
			\label{90}
		\end{gather}
		Assertion 1 of the theorem follows from equality {\color{black}\eqref{89}}.
		
		Let us prove assertion 2. By virtue of the reality of $Y_\lambda(b)$ for
		$\lambda\in\Lambda_1$ and {\color{black}\eqref{90}}  we have:
		\begin{gather}
			\rho_1(\lambda)=\overline{\rho_2(\lambda)},
			\quad
			\text{if }|\rho_1(\lambda)|=1;
			\qquad
			\rho_1(\lambda)=\frac{1}{\rho_2(\lambda)}\in\mathbb R^1,
			\quad
			\text{if }|\rho_1(\lambda)|\ne1.
			\notag
		\end{gather}
		Therefore $\lambda\in\Lambda_1$ is an eigenvalue
		of the boundary value problem
		{\color{black}\eqref{87}}, {\color{black}\eqref{88}} (and hence of the boundary value problem
		{\color{black}\eqref{51}}, {\color{black}\eqref{52}}, {\color{black}\eqref{86}}) if and only if at least
		one of the multipliers is equal to $e^{i\varphi}$.
		If $\varphi\ne0,\pi$, only one of the two multipliers
		can be equal to $e^{i\varphi}$. Hence, for $\varphi\ne0,\pi$,
		the eigenvalues are simple.
		Assertion 2 is proved.
		
		Let us prove assertions 3, 4.
		Let $\varphi=0$ or $\varphi=\pi$.
		Then $\lambda$ is an eigenvalue of the boundary value problem
		{\color{black}\eqref{51}}, {\color{black}\eqref{52}}, {\color{black}\eqref{86}} if and only if both
		multipliers are equal to $1$ or $-1$, respectively.
		
		In this case, simplicity of the eigenvalue is equivalent to the fact
		that the pair of multipliers equal to $1$, respectively $-1$,
		has only one eigenvector of the monodromy matrix
		$Y_\lambda(b)$, and hence $Y_\lambda(b)$ is similar to the Jordan block
		\begin{gather}
			\begin{pmatrix}
				1 & 1\\
				0 & 1
			\end{pmatrix},
			\quad \text{respectively}
			\begin{pmatrix}
				-1 & 1\\
				0 & -1
			\end{pmatrix}.\notag
		\end{gather}

		Moreover, by {\color{black}Theorem \ref{theorem5}} and {\color{black}\eqref{89}}, simplicity of the eigenvalue
		$\lambda$ of problem {\color{black}\eqref{51}}, {\color{black}\eqref{52}}, {\color{black}\eqref{86}} for
		$\varphi=0$ or $\varphi=\pi$ is equivalent to
		
		\begin{gather}
			\Delta(\lambda)=1
			\qquad
			\text{respectively}\qquad
			\Delta(\lambda)=-1,
			\qquad
			\dot\Delta(\lambda)\ne0.
			\notag
		\end{gather}
		
		To continue the proof, we use the rules governing the motion
		of the multipliers along the unit circle as
		$\lambda\in\Lambda_1$ increases.
		An analysis of the proofs of the assertions in {\color{black}\cite[Ch.~III]{22}} shows that
		when $\lambda$ enters an equation of type {\color{black}\eqref{87}} nonlinearly, these
		rules remain the same as in the case of linear dependence.
		
		Namely, if the multipliers $\rho_1(\lambda)$ and $\rho_2(\lambda)$ on the unit circle
		do not coincide, they move
		along the circle toward each other. Therefore, since
		\begin{gather}
			\Delta(\lambda)
			=
			\frac12\left(\rho_1(\lambda)+\rho_2(\lambda)\right),
			\notag
		\end{gather}
		$\Delta(\lambda)$ decreases monotonically as the multipliers move
		along the circle from the point $1$ to the point $-1$, and $\Delta(\lambda)$
		increases monotonically as they move from the point $-1$ to the point $1$.
		
		When the multipliers meet at the point $1$ or $-1$, two
		cases are possible.
		
		$1$ case. The multipliers leave the circle (if and only if
		the monodromy matrix $Y_\lambda(b)$ is similar to the Jordan block
		
		\begin{gather}
			\begin{pmatrix}
				1 & 1\\
				0 & 1
			\end{pmatrix}
			\qquad\text{or}\qquad
			\begin{pmatrix}
				-1 & 1\\
				0 & -1
			\end{pmatrix}
			\notag
		\end{gather}
		respectively), and hence $\Delta(\lambda)$ continues to increase,
		respectively decrease.
		
		$2$ case. The multipliers ``move apart'', remaining on the circle
		(if and only if the pair of multipliers equal to $1$,
		respectively $-1$, has two linearly independent eigenvectors
		of the monodromy matrix $Y_\lambda(b)$), and hence the corresponding
		$\lambda$ is a point of maximum, respectively a point of minimum,
		of $\Delta(\lambda)$.
		
		Moreover, by {\color{black}Theorem \ref{theorem5}} and {\color{black}\eqref{89}}, an eigenvalue $\lambda$
		of problem {\color{black}\eqref{51}}, {\color{black}\eqref{52}}, {\color{black}\eqref{86}} has multiplicity two for $\varphi=0$ or
		$\varphi=\pi$ if and only if
		\begin{gather}
			\Delta(\lambda)=1,
			\qquad
			\text{respectively}\qquad
			\Delta(\lambda)=-1,
			\qquad
			\dot\Delta(\lambda)=0.
			\notag
		\end{gather}
		Assertions 3, 4 follow from the above.
		The theorem is proved.
	\end{proof}
	
	In the case of system {\color{black}\eqref{1}} corresponding to the Sturm--Liouville equation,
	the main results (Theorems 3.1, 3.2) of {\color{black}\cite{4}} follow from {\color{black}Theorems \ref{theorem5}, \ref{theorem6}}.
	In {\color{black}\cite{4}}, these results were proved using the specific features of the
	Sturm--Liouville equation by methods completely different from those used
	in the present paper.


\begin{thebibliography}{99}
		
		\bibitem{1}
		F. Atkinson,
		\textit{Discrete and Continuous Boundary Problems},
		Acad. Press, New York--London, 1964.
		
		\bibitem{1a} 
		T. Ya. Azizov, I. S. Iokhvidov, Linear operators in spaces with an indefinite metric, 
		John Wiley \& Sons, Chichester, 1989.
		
		\bibitem{2}
		J. Behrndt, S. Hassi, H. de Snoo,
		\textit{Boundary Value Problems, Weyl Functions, and Differential Operators}.
		
		\bibitem{2a} 
		V. M. Bruk,
		Linear relations in a space of vector functions,
		Math. Notes 24 (1979), 767--773.
		
		
		\bibitem{3}
		Yu. L. Daletskiy and M. G. Krein,
		\textit{Stability of Solutions of Differential Equations in Banach Space},
		Amer. Math. Soc., Providence, RI, 1956.
		
		\bibitem{4}
		F. Gesztesy, R. Nichols, and M. Zinchenko,
		On Eigenvalue Multiplicities of Self-Adjoint Regular Sturm--Liouville Operators,
		J. Math. Phys. Anal. Geom. 20 (2024), No.~4, 463--480.
		
		\bibitem{4a} 
		F. Gesztesy, R. Nichols, M. Zinchenko, 
		Sturm-Liouville operators, their spectral theory, and some applications, American Mathematical Society, Providence, RI, 2024.
		
		
		
		\bibitem{6}
		I. C. Gohberg and M. G. Krein,
		\textit{Theory of Volterra Operators in Hilbert Space and its Applications},
		Amer. Math. Soc., Providence, RI, 1970.
		
		\bibitem{7}
		M.~L. Gorbachuk, A.~N. Kochubej, M.~A. Rybak,
		Dissipative extensions of differential operators
		in a space of vector functions,
		Dokl. Akad. Nauk SSSR 205 (1972), No.~5, 1029--1032;
		Sov. Math., Dokl. 13, 1063--1067 (1972).
		
		\bibitem{8}
		V. I. Gorbachuk and M. L. Gorbachuk,
		\textit{Boundary Value Problems for Operator Differential Equations},
		Kluwer Academic Publishers, Dordrecht--Boston--London, 1991.
		
		\bibitem{9}
		V. I. Khrabustovskyi,
		Spectral analysis of periodic systems with degenerate weight on the axis
		and half-axis,
		J. Soviet Math. 48 (1990), No.~3, 345--355.
		
		\bibitem{10}
		V. I. Khrabustovskyi,
		On the Characteristic Operators and Projections and on the Solutions
		of Weyl Type of Dissipative and Accumulative Operator Systems.
		I. General Case,
		J. Math. Phys. Anal. Geom. 2 (2006), No.~2, 144--175;
		II. Abstract Theory, No.~3, 299--317;
		III. Separated Boundary Conditions, No.~4, 449--473.
		
		\bibitem{11}
		V. I. Khrabustovskyi,
		Expansion in Eigenfunctions of Relations Generated by Pair of Differential
		Expressions,
		Methods Funct. Anal. Topol. 15 (2009), No.~2, 133--151.
		
		\bibitem{12}
		V. I. Khrabustovskyi,
		Analogs of Generalized Resolvents for Relations Generated by Pair of
		Differential Operator Expressions One of which Depends of Spectral Parameter
		in Nonlinear Manner,
		J. Math. Phys. Anal. Geom. 9 (2013), No.~4, 496--535.
		
		\bibitem{13}
		V. I. Kogan and F. S. Rofe-Beketov,
		On Square Integrable Solutions of Systems of Differential Equations
		of Arbitrary Order,
		Proc. Roy. Soc. Edinburgh, Sect. A 74 (1975), 5--40.
		
		\bibitem{14}
		M.~G. Krein,
		Fundamental properties of the $\lambda$-stability zones of a canonical system
		of linear differential equations with periodic coefficients,
		Collection in Memory of A.~A. Andronov,
		Moscow, Academy of Sciences of the USSR, 1955, pp.~413--498;
		Foundations of the theory of $\lambda$-zones of stability
		of a canonical system of linear differential equations
		with periodic coefficients,
		Amer. Math. Soc. Transl. (2) 120 (1983), 1--70.
		
		\bibitem{15}
		M. Lesch and M. Malamud,
		On the Deficiency Indices and Self-Adjointness of Symmetric Hamiltonian Systems,
		J. Differential Equations 189 (2003), 556--615.
		
		\bibitem{16}
		S. A. Orlov,
		Nested Matrix Discs that Depend Analytically on a Parameter, and Theorems
		on the Invariance of the Ranks of the Radii of the Limit Matrix Discs,
		Math. USSR Izv. 10 (1976), 565--613.
		
		\bibitem{17}
		S. A. Orlov,
		Description of the Green Functions of Canonical Differential Systems I, II,
		J. Sov. Math. 5 (1990), No.~5, 3372--3377; No.~6, 3500--3508.
		
		\bibitem{18}
		F. S. Rofe-Beketov,
		Self-Adjoint Extensions of Differential Operators in a Space of
		Vector-Valued Functions,
		Teor. Funkts. Anal. Prilozh. 8 (1969), 3--24.
		
		\bibitem{19}
		F. S. Rofe-Beketov and A. M. Kholkin,
		\textit{Spectral Analysis of Differential Operators, Interplay Between
			and Oscillatory Properties},
		World Scientific Monograph Series in Mathematics, Vol.~7,
		New York, 2005.
		
		\bibitem{19a} 
		L. A. Sakhnovich, Spectral heory of Canonical Differential Systems. Method of Operator Identities, Birkhäuser, Basel, 1999.
		
		\bibitem{20}
		A.~V. Straus,
		On spectral functions of an even-order differential operator,
		Dokl. Akad. Nauk SSSR 115 (1957), No.~1, 67--70.
		
		\bibitem{21}
		H. Weyl,
		Über das Pick--Nevanlinnasche Interpolationsproblem und sein infinitesimales
		Analogon,
		Ann. Math. 2(36) (1935), 236--254.
		
		\bibitem{22}
		V. A. Yakubovich and V. M. Starzhinskii,
		\textit{Linear Differential Equations with Periodic Coefficients and Their
			Applications},
		John Wiley and Sons, New York--Toronto,
		Israel Program of Scientific Translation, Vol.~1,
		Jerusalem--London, 1975.
		
		\bibitem{23}
		A. Zettl,
		\textit{Sturm--Liouville Theory},
		Math. Surv. Monographs, 121,
		Amer. Math. Soc., Providence, RI, 2005.
		
		
	\end{thebibliography}
\end{document}